\documentclass[11pt,letterpaper,reqno]{amsart}
\usepackage[hmargin=1in,vmargin=.9in]{geometry}
\usepackage{amsmath,amssymb,amsthm,mathtools}
\usepackage{enumitem,xparse,microtype,needspace}
\usepackage[monochrome]{xcolor}
\usepackage[hypertexnames=false]{hyperref}
\hypersetup{colorlinks=true,linkcolor=black,citecolor=black,urlcolor=black,
 pdftitle={Smooth Modules for Affine Lie Superalgebras},pdfauthor={}}
\makeatletter
\renewcommand{\subsection}{\@startsection{subsection}{2}
 \z@{.8\linespacing\@plus.4\linespacing}{.5\linespacing}
 {\normalfont\bfseries}}
\makeatother
\numberwithin{equation}{section}
\theoremstyle{plain}
\newtheorem{lemma}{Lemma}[section]
\newtheorem{theorem}[lemma]{Theorem}
\newtheorem{proposition}[lemma]{Proposition}
\newtheorem{corollary}[lemma]{Corollary}
\newtheorem{maintheorem}{Theorem}

\theoremstyle{definition}

\newtheorem{example}[lemma]{Example}
\newtheorem{remark}[lemma]{Remark}

\newcommand{\C}{\mathbb C}
\newcommand{\Z}{\mathbb Z}

\newcommand{\g}{\mathfrak g}
\newcommand{\ghat}{\widehat{\mathfrak g}}
\newcommand{\gtilde}{\widetilde{\mathfrak g}}
\newcommand{\osp}{\mathfrak{osp}(1|2)}
\newcommand{\Mhat}{\widehat M}
\newcommand{\Mtilde}{\widetilde M}

\newcommand{\btheta}{\boldsymbol\theta}
\newcommand{\Span}{\operatorname{span}}
\newcommand{\Ht}{\operatorname{Ht}}
\newcommand{\htf}{\operatorname{ht}}

\newcommand{\sdim}{\operatorname{sdim}}
\newcommand{\End}{\operatorname{End}}
\newcommand{\normalorder}[1]{\mathopen{:}#1\mathclose{:}}
\newcommand{\emptytuple}{\mathbf0}
\newcommand{\zeroindex}{\mathbf0}

\title[Smooth modules for affine Lie superalgebras]
 {Smooth Modules for Affine Lie Superalgebras}
\author{Lingen Ding}
\address{School of Mathematics, Foshan University, Foshan 528000, P.R. China}
\email{lingending@fosu.edu.cn}
\author{Xiangqian Guo}
\address{School of Mathematics and Information Science, Guangzhou University, Guangzhou, P.R. China}
\email{guoxq@gzhu.edu.cn}
\author{Yan Wang}
\author{Jiaxuan Yao}
\date{}
\begin{document}
\begin{abstract}
We construct smooth modules for untwisted affine Lie superalgebras.
For affine $\osp$, we give an irreducibility criterion and determine
how parity reversal allows distinct inducing data to yield isomorphic
modules. For an admissible triple $(N_1,N_2,r)$ and an even Lie superalgebra homomorphism
$\varphi$ with $\varphi(h(N_1+N_2+1))\ne0$, we classify the submodules
and simple subquotients at the critical level and give Wakimoto
realizations of both standard modules at every level.
\end{abstract}

\maketitle

\section{Introduction}\label{sec:introduction}
{\color{black}
Smooth modules form an important class of representations of affine
Lie superalgebras. For an affine Lie superalgebra $\ghat$, smooth
modules of level $\kappa$ are precisely the weak modules for the
universal affine vertex superalgebra $V^\kappa(\g)$. At noncritical
levels, the Sugawara construction gives an action of the Virasoro
algebra on every such module (Proposition~\ref{prop:general-sugawara}),
providing a direct link with two-dimensional conformal field theory.

Among the best-known examples of smooth modules are integrable highest
weight modules~\cite{KW1994,KW2001,RaoFutorny2009}. For affine $\osp$,
highest weight and relaxed highest weight modules have been studied
in~\cite{CHT2024,CFK2018,SRW2018,Wood2020}. For $\widehat{\mathfrak{sl}}_2$,
Adamovi\'c, L\"u and Zhao~\cite{ALZ2016} studied Whittaker modules.
Other families of smooth modules were constructed
in~\cite{FGXZ2025,NXZ2024}. In this paper we construct
 a class of
smooth modules
for untwisted affine Lie superalgebras by inducing from one-dimensional
modules over suitable subsuperalgebras.

Let $\g$ be a finite-dimensional basic classical simple Lie superalgebra
with Cartan subalgebra $\mathfrak h$ and root system $\Delta$.
Futorny, Guo, Xue and Zhao~\cite{FGXZ2025} assign a pair of integers
to each simple root. We assign an integer $N_\alpha$ to each root
$\alpha\in\Delta$, and set
\[
 S=(\mathfrak h\otimes\C[t])\oplus\C K\oplus
 \bigoplus_{\alpha\in\Delta}\g_\alpha\otimes t^{N_\alpha+1}\C[t].
\]
We give necessary and sufficient conditions on the integers $N_\alpha$
for $S$ to be a Lie subsuperalgebra of $\ghat$. We then construct the
smooth module $\Mhat(\varphi)=U(\ghat)\otimes_{U(S)}\C_\varphi$
by inducing from a one-dimensional even $S$-module $\C_\varphi$.
For $\g=\osp$, we have four integers, $N_1,N_2$ for the odd roots
and $N_3,N_4$ for the even roots. If $N_1+N_2,N_3+N_4\ge-1$,
irreducibility forces $N_1+N_2=N_3+N_4$
(Proposition~\ref{prop:balanced-cutoffs}). When the common sum is
nonnegative, the four integers reduce to an admissible triple
$(N_1,N_2,r)$, where $r=(2N_1+1-N_3)/2$.

For the $\widehat{\mathfrak{sl}}_2$-modules of~\cite{FGXZ2025}, the
isomorphism class determines the bounds for both roots and $\varphi$.
For affine $\osp$, isomorphic modules have the same bounds
for the even roots, but those for the odd roots may differ. Indeed, an odd root
vector can produce a new cyclic vector of opposite parity. Since the
parity reversal functor $\Pi$ satisfies $\Pi^2\cong\mathrm{Id}$,
distinct inducing data may give rise to isomorphic modules
(Theorem~\ref{thm:affine-isomorphism-classification}).

Fix an admissible triple $(N_1,N_2,r)$ and let $N=N_1+N_2+1$.
Write $\varphi=\varphi_{N_1,N_2,r}$ for the inducing Lie superalgebra homomorphism and
$\kappa=\varphi(K)$ for the level.

When $\varphi(h(N))\ne0$, spectral flow and parity reversal reduce
the irreducibility problem to two standard cases. We obtain the
following criterion.
\par}

\begin{maintheorem}[Theorem~\ref{thm:general-simplicity}]
\(\Mhat(\varphi)\) is irreducible if and only if \(\varphi(h(N))\ne0\) and \(\kappa\ne-3/2\).
\end{maintheorem}

{\color{black}By Theorem~A, $\Mhat(\varphi)$ is always reducible at the critical
level. When $\varphi(h(N))\ne0$, we use the central Sugawara operators
$T(n)$ to classify its submodules and irreducible subquotients.\par}
\begin{maintheorem}[Lemmas~\ref{lem:critical-coefficient-basis}, \ref{lem:critical-ideal-correspondence} and Theorem~\ref{thm:critical-simple-subquotients}]
Suppose that $\varphi(h(N))\ne0$ and $\kappa=-3/2$.
\begin{enumerate}[label=(\arabic*),leftmargin=*,itemsep=2pt]
\item $\Mhat(\varphi)$ is free over the polynomial algebra
$\C[T(N-i)\mid i>0]$. The map $I\mapsto I\Mhat(\varphi)$ is a bijection
from the ideals of this algebra to the submodules of $\Mhat(\varphi)$.
\item As $\btheta=(\theta_i)_{i>0}$ ranges over $\C^{\Z_{>0}}$, the quotients
\[
 M(\varphi;\btheta)=\Mhat(\varphi)\Big/\sum_{i>0}
 \bigl(T(N-i)-\theta_i\bigr)\Mhat(\varphi)
\]
form a complete set of pairwise nonisomorphic irreducible subquotients
of $\Mhat(\varphi)$.
\end{enumerate}
\end{maintheorem}

The rest of the paper is organized as follows. Section~2 gives the general construction and its relation to Takiff
modules. Section~3 treats the reduction to the standard triples,
singular vectors, irreducibility and isomorphisms for affine $\osp$.
Section~\ref{sec:extended} studies modules for the extended affine
superalgebra and their tensor products with evaluation modules.
{\color{black}In Section~\ref{sec:wakimoto}, we give Wakimoto realizations of both
standard modules at every level when $\varphi(h(N))\ne0$
(Theorem~\ref{thm:wakimoto-realization}). For these two families,
we use the Miura map to realize the quotients $M(\varphi;\btheta)$
in Theorem~B on ghost Fock spaces
(Proposition~\ref{prop:critical-wakimoto-miura}).}

Throughout, all vector spaces and algebras are over the field of complex numbers \(\C\).
By a superalgebra we mean a $\Z_2$-graded algebra, where $\Z_2=\Z/2\Z=\{\bar0, \bar1\}$. All modules and submodules over a superalgebra are supermodules, i.e.,
\(\Z_2\)-graded modules. Homogeneous elements or homomorphisms of degree-$\bar0$ are called even, and those of degree-$\bar1$ are called odd. All isomorphisms are even unless stated otherwise. Since the cyclic vector is even, parity is part of the isomorphism
classification. We write \(|a|\) for the parity of a homogeneous element \(a\) and
\(U(\mathfrak a)\) for the universal enveloping superalgebra of a Lie
superalgebra \(\mathfrak a\).
Let $\C_{\bar0}$ be the one-dimensional Lie superalgebra with zero odd part. An even Lie superalgebra homomorphism
\(\varphi\colon\mathfrak a\to\C_{\bar0}\) is a linear map vanishing on
\(\mathfrak a_{\bar1}\) and on \([\mathfrak a,\mathfrak a]\).
Our sign convention for tensor products of modules is
\[
 a(v\otimes w)=av\otimes w+(-1)^{|a||v|}v\otimes aw
\]
for homogeneous \(a,v,w\).

\section{Preliminaries }
Sections~\ref{subsec:general-affine}--\ref{subsec:takiff-verma}
recall the general background on affine Lie superalgebras, the
Segal--Sugawara construction, induced smooth modules and their Takiff realization.
In Section~\ref{subsec:osp-specialization}, we specialize to $\g=\osp$,
introduce the inducing subalgebras $S_{(N_1,N_2,r)}$ and the modules
$\Mhat(\varphi_{N_1,N_2,r})$, and relate them to Takiff modules.

\subsection{Affine Lie superalgebras, vertex superalgebras and Sugawara operators}
\label{subsec:general-affine}\label{subsec:general-vertex}
Let \(\g=\g_{\bar 0}\oplus\g_{\bar1}\) be a finite-dimensional basic classical simple Lie superalgebra
equipped with a nondegenerate even supersymmetric invariant bilinear form
\((\cdot,\cdot)\). Consider the
loop superalgebra \(\mathcal L(\g)=\g\otimes\C[t,t^{-1}]\) and its
central extension \(\ghat :=\mathcal L(\g)\oplus\C K\), with bracket
\[
 [a\otimes t^m,b\otimes t^n]
 =[a,b]\otimes t^{m+n}+m(a,b)\,\delta_{m+n,0}K
\]
for homogeneous \(a,b\in\g\) and \(m,n\in\Z\), where \(K\) is even
and central. Let \(d=t\frac{d}{dt}\) be the even degree derivation of
\(\mathcal L(\g)\). Then
\[
 \gtilde=\mathcal L(\g)\oplus\C K\oplus\C d
\]
has the natural semidirect sum Lie superalgebra structure determined by
\([d,a\otimes t^n]=n\,a\otimes t^n\) and \([d,K]=0\).
The Lie superalgebras \(\ghat\) and \(\gtilde\) are the {\it untwisted}
affine Lie superalgebras associated with \(\g\).

Regard \(\g\) as a subsuperalgebra of \(\ghat\subseteq\gtilde\) by
identifying \(a\otimes1=a\), and write \(a(n)=a\otimes t^n\) for
\(n\in\Z\), with \(|a(n)|=|a|\).

Both affine superalgebras have natural \(\Z\)-gradings:
\[
 \ghat=\bigoplus_{i\in\Z}\ghat_i, \ \text{and}
 \
\gtilde=\bigoplus_{i\in\Z}\gtilde_i,
\]
where \(\ghat_i=\gtilde_i=\g\otimes t^i\) for \(i\ne0\),
\(\ghat_0=\g\oplus\C K\) and
\(\gtilde_0=\g\oplus\C K\oplus\C d\).
For any \(n\in\Z_{\ge0}\), denote
\(\ghat_{\ge n}=\bigoplus_{i\ge n}\ghat_i\). A \(\ghat\)-module or \(\gtilde\)-module has
\emph{level} \(\kappa\in\C\) if \(K\) acts by multiplication by \(\kappa\).
A module \(M\) over \(\ghat\) or \(\gtilde\) is called \textbf{smooth} if
\(
 \text{for every }v\in M,\text{ there exists }n\in\Z_{>0}
 \text{ such that }\ \ghat_{\ge n}\,v=0.
\)

Let \(\mathfrak h\subseteq\g_{\bar0}\) be a
Cartan subalgebra and \(\Delta\) the root system of \(\g\) with
respect to \(\mathfrak h\). Choose simple roots
\(\alpha_1,\ldots,\alpha_l\), and denote by \(\Delta^+\) the
corresponding set of positive roots.
For \(\alpha\in\Delta^+\), choose homogeneous root vectors
\(e_\alpha\in\g_\alpha\) and \(f_\alpha\in\g_{-\alpha}\) with
\((e_\alpha,f_\alpha)\ne0\), and set
\(h_\alpha=[e_\alpha,f_\alpha]\in\mathfrak h\).
We write $\mathfrak h(0)=\mathfrak h\otimes1$.

Any \(\ghat\)-module \(M\) induces a \(\gtilde\)-module
\(\C[d]\otimes M\), which is free over \(\C[d]\). Conversely, every
\(\gtilde\)-module can be regarded as a \(\ghat\)-module by restriction.

We recall the affine vertex superalgebra construction from \cite{Kac1998}.
For \(\kappa\in\C\), let \(\C_\kappa\) be the one-dimensional even
\(\ghat_{\ge0}\)-module on which \(\g\otimes\C[t]\) acts trivially
and \(K\) acts by multiplication by \(\kappa\). The generalized Verma module
\[
 V^\kappa(\g)=U(\ghat)\otimes_{U(\ghat_{\ge0})}\C_\kappa
\]
has a natural vertex superalgebra structure as follows. For \(a\in\g\),
define the formal distribution
\[
 a(z)=\sum_{n\in\Z}a(n)z^{-n-1}.
\]
The affine commutation relations become
\[
 [a(z),b(w)]=[a,b](w)\delta(z-w)+(a,b)K\partial_w\delta(z-w)
\]
for homogeneous \(a,b\in\g\). Here
\(\delta(z-w)=\sum_{n\in\Z}z^{-n-1}w^n\), and the bracket denotes
the supercommutator.

The state--field correspondence
\(Y\colon V^\kappa(\g)\to(\End V^\kappa(\g))[[z,z^{-1}]]\) is given by
\[
\begin{aligned}
 Y\bigl(a_1(-n_1-1)\cdots a_s(-n_s-1)\mathbf1,z\bigr)=\frac{1}{n_1!\cdots n_s!}
\normalorder{\partial_z^{n_1}a_1(z)\cdots
\partial_z^{n_s}a_s(z)},
\end{aligned}
\]
for \(s\ge1\), homogeneous \(a_1,\ldots,a_s\in\g\), and
\(n_1,\ldots,n_s\in\Z_{\ge0}\). Here \(\mathbf1=1\otimes1\)
is the vacuum vector, \(Y(\mathbf1,z)=\operatorname{id}\), and
\(\normalorder{\ \cdot\ }\) denotes the supernormal ordered product,
defined for homogeneous \(a,b\in\g\) by
\[
 \normalorder{a(m)b(n)}:=
 \begin{cases}
   a(m)b(n),&m<0,\\
   (-1)^{|a||b|}b(n)a(m),&m\ge0.
 \end{cases}
\]
For homogeneous fields $A_1(z),\ldots,A_s(z)$ with $s\ge3$, normal products are taken from right to left,
\[
 \normalorder{A_1(z)\cdots A_s(z)}
 =\normalorder{A_1(z)\bigl(\normalorder{A_2(z)\cdots A_s(z)}\bigr)}.
\]

We have
\[
a(z)=Y(a(-1)\mathbf1,z)=\sum_{n\in \Z}a(n)z^{-n-1},
\]
for \(a\in\g\).
It is well known that smooth modules over \(\ghat\) of level
$\kappa$  are exactly the
\(\Z_2\)-graded weak \(V^\kappa(\g)\)-modules.

Recall the well-known Segal-Sugawara construction of a conformal element in \(V^\kappa(\g)\).
Choose a homogeneous basis \((a_i)_{i\in I}\) of \(\g\), with right
dual basis \((a^i)_{i\in I}\) satisfying \((a_i,a^j)=\delta_{ij}\) and
\(|a_i|=|a^i|\). Set
\(\sdim\g=\dim\g_{\bar0}-\dim\g_{\bar1}\).
 Let \(2h^\vee\) be the scalar by which the quadratic Casimir
\(\sum_{i\in I}(-1)^{|a_i|}a_i a^i\) associated with \((\cdot,\cdot)\)
acts on the adjoint module \(\g\).
Define the quadratic field
\[
 T(z)=\sum_{i\in I}(-1)^{|a_i|}\normalorder{a_i(z)a^i(z)}
 =\sum_{n\in\Z}T(n)z^{-n-2}.
\]
In particular,
\begin{equation}\label{eq:general-sugawara-operators}
 T(n)=\sum_{i\in I}\Bigl(
 \sum_{m<0}(-1)^{|a_i|}a_i(m)a^i(n-m)
 +\sum_{m\ge0}a^i(n-m)a_i(m)\Bigr).
\end{equation}

If \(\kappa\ne-h^\vee\), the Sugawara conformal vector is
\begin{align*}
 &\omega=\frac{1}{2(\kappa+h^\vee)}
 \sum_{i\in I}(-1)^{|a_i|}a_i(-1)a^i(-1)\mathbf1,\\
 &Y(\omega,z)=\frac{T(z)}{2(\kappa+h^\vee)}
=\sum_{n\in\Z}L(n)z^{-n-2}.
\end{align*}
It gives \(V^\kappa(\g)\) its standard conformal vertex superalgebra
structure, also called the \emph{universal affine vertex operator superalgebra}.
The following are the standard Segal--Sugawara relations
\cite[Section~5.7]{Kac1998}.

\begin{proposition}\label{prop:general-sugawara}
On every smooth \(\ghat\)-module of level \(\kappa\), each \(T(m)\) is well-defined,  and
\[
 [T(m),a(n)]=-2(\kappa+h^\vee)n\,a(m+n)
 \qquad(a\in\g,\ m,n\in\Z).
\]
On a smooth module of level \(\kappa\ne-h^\vee\), the operators
\(L(m)=T(m)/\bigl(2(\kappa+h^\vee)\bigr)\) satisfy
\begin{equation}\label{eq:general-sugawara-virasoro}
\begin{aligned}
 [L(m),a(n)]&=-n\,a(m+n),\\
 [L(m),L(n)]&=(m-n)L(m+n)
 +\frac{c_\kappa}{12}(m^3-m)\delta_{m+n,0},
\end{aligned}
\end{equation}
where \(c_\kappa=\kappa\sdim\g/(\kappa+h^\vee)\).
At the critical level \(\kappa=-h^\vee\), every \(T(m)\) commutes with
\(\ghat\).
\end{proposition}

On smooth \(\gtilde\)-modules the affine Casimir operator
\begin{equation}\label{eq:general-affine-casimir}
 \Omega=2(K+h^\vee)d+T(0)
\end{equation}
commutes with \(\gtilde\).

\subsection{Construction of smooth modules}\label{subsec:general-construction}
In this subsection, we introduce a family of smooth $\ghat$-modules.

Fix a triangular decomposition
$\g=\mathfrak n^-\oplus\mathfrak h\oplus\mathfrak n^+$
with root system $\Delta$. For each $\alpha\in\Delta$, choose an integer
$N_\alpha$. Let $S$ be the subspace of $\ghat$ given by
\[
S=(\mathfrak h\otimes\C[t])\oplus\C K
\oplus\bigoplus_{\alpha\in\Delta}
\bigl(\g_\alpha\otimes t^{N_\alpha+1}\C[t]\bigr).
\]
Then $S$ is a Lie subsuperalgebra if and only if
$N_{\alpha+\beta}\le N_\alpha+N_\beta+1$
for $\alpha+\beta\in\Delta$ with $[\g_\alpha,\g_\beta]\ne0$, and
$-2\le N_\alpha+N_{-\alpha}$ for $[\g_\alpha,\g_{-\alpha}]\ne0$.

Consider any even Lie superalgebra homomorphism
$\varphi:S\longrightarrow\C_{\bar0}$. Then
\[
\varphi(a(j))=0\qquad(a\in\g_\alpha,\ \alpha\in\Delta,\ j>N_\alpha).
\]
Moreover, $\varphi(h_\alpha(j))=0$ for every
$h_\alpha\in[\g_\alpha,\g_{-\alpha}]$ and every positive integer $j$
with $j\ge N_\alpha+N_{-\alpha}+2$.
Since $\g$ is a basic classical Lie superalgebra, $\g=[\g,\g]$ and
hence there exists some $n_0\in\Z_{>0}$ such that
\(
\ghat_{\ge n_0}\subseteq S\  \text{and}\
\varphi(\ghat_{\ge n_0})=0\).

Let $\C_\varphi$ be the one-dimensional even $S$-module such that
\[
gv=\varphi(g)v,\qquad g\in S,\ v\in\C_\varphi.
\]
Then we can form the induced $\ghat$-module
\[
\Mhat(\varphi)=U(\ghat)\otimes_{U(S)}\C_\varphi,
\]
and the induced $\gtilde$-module
\[
\Mtilde(\varphi)=U(\gtilde)\otimes_{U(S)}\C_\varphi
\cong\C[d]\otimes\Mhat(\varphi),
\]
where the last identification is as vector spaces.
The canonical generator $u=1\otimes1$ is an $\mathfrak h(0)$-weight
vector. Thus both $\Mhat(\varphi)$ and $\Mtilde(\varphi)$
are $\mathfrak h(0)$-weight modules of level $\varphi(K)$.
Moreover, both $\Mhat(\varphi)$ and $\Mtilde(\varphi)$
are smooth modules over $\ghat$ and $\gtilde$, respectively.

As a special case, take $N_\alpha=N'$ for $\alpha\in\Delta^+$ and
$N_\alpha=N$ for $\alpha\in-\Delta^+$, where $N,N'\ge-1$ and
$N+N'\ge0$. Denote the resulting subalgebra by $\mathcal S_{N',N}$. The
conditions above hold with $n_0=N+N'+2$.
For $N\ge1$, the modules induced from $\mathcal S_{-1,N}$ can also be
obtained from Verma modules for the Takiff superalgebra of $\g$.

\subsection{Connection with the Takiff superalgebra}\label{subsec:takiff-verma}
\begingroup
\setlength{\abovedisplayskip}{12pt plus 2pt minus 2pt}
\setlength{\belowdisplayskip}{12pt plus 2pt minus 2pt}
\setlength{\abovedisplayshortskip}{8pt plus 2pt minus 2pt}
\setlength{\belowdisplayshortskip}{10pt plus 2pt minus 2pt}
Retain the triangular decomposition from
Section~\ref{subsec:general-construction} and fix $N\ge1$. The Takiff superalgebra is
\[
 \mathcal T_N(\g)
 =\bigl(\g\otimes\C[t]\bigr)\big/\bigl(\g\otimes t^{N+1}\C[t]\bigr)
 =\g\otimes\bigl(\C[t]/(t^{N+1})\bigr).
\]
The triangular decomposition of $\g$ induces
\[
 \mathcal T_N(\g)=\mathcal T_N(\g)^-\oplus
 \mathcal T_N(\g)^0\oplus\mathcal T_N(\g)^+,
\]
where $\mathcal T_N(\g)^\pm=\mathfrak n^\pm\otimes
\bigl(\C[t]/(t^{N+1})\bigr)$ and
$\mathcal T_N(\g)^0=\mathfrak h\otimes
\bigl(\C[t]/(t^{N+1})\bigr)$.
Let $\psi:\mathcal T_N(\g)^0\to\C_{\bar0}$ be an even Lie superalgebra homomorphism.
Define a one-dimensional
even module $\C_\psi$ on $\C$ over
$\mathcal T_N(\g)^0\oplus\mathcal T_N(\g)^+$ by
\[
 (a+b)\cdot1=\psi(b)\,1,\qquad
\ a\in\mathcal T_N(\g)^+, \text{and }
 \ b\in\mathcal T_N(\g)^0.
\]
Then we get the induced \(\mathcal T_N(\g)\)-module
\[
 V(\psi)=U(\mathcal T_N(\g))
 \otimes_{U(\mathcal T_N(\g)^0\oplus\mathcal T_N(\g)^+)}\C_\psi.
\]
The canonical generator $u=1\otimes1$ of $V(\psi)$ is a highest-weight
vector with respect to $\mathfrak h\otimes1$.

Now we can regard $V(\psi)$ as a $\ghat_{\ge0}$-module by pullback along $\g\otimes\C[t]\longrightarrow \mathcal T_N(\g)$
and requiring that $K$ acts as multiplication by a scalar $\kappa$.  We then form
the affine induced module
\[
 M(\psi,\kappa)=U(\ghat)\otimes_{U(\ghat_{\ge0})}V(\psi).
\]
For the subalgebra $\mathcal S_{-1,N}$ introduced in
Section~\ref{subsec:general-construction},
define an even Lie superalgebra homomorphism $\varphi_N\colon\mathcal S_{-1,N}\to\C_{\bar0}$ by
\[
 \varphi_N(K)=\kappa,\qquad
 \varphi_N(h(j))=
 \begin{cases}\psi(h(j)),&0\le j\le N,\\0,&j>N,\end{cases}
 \qquad h\in\mathfrak h,
\]
and by zero on all root spaces in $\mathcal S_{-1,N}$. The associated affine module is
\[
 \Mhat(\varphi_N)=U(\ghat)\otimes_{U(\mathcal S_{-1,N})}\C_{\varphi_N}.
\]
\begin{lemma}\label{lem:takiff-affine-identification}
There is an even isomorphism of $\ghat$-modules
\[
M(\psi,\kappa)\cong\Mhat(\varphi_N).
\]
\end{lemma}
\begin{proof}
    In $M(\psi,\kappa)$, we have $a(1\otimes u)=\varphi_N(a)(1\otimes u)$
for all $a\in\mathcal S_{-1,N}$. The universal property gives an even
surjective $\ghat$-homomorphism from $\Mhat(\varphi_N)$ to $M(\psi,\kappa)$ sending its canonical generator to
$1\otimes u$. The super-PBW theorem gives injectivity.
\end{proof}

\subsection{Affine \texorpdfstring{$\osp$}{osp(1|2)}}
\label{subsec:osp-specialization}\label{subsec:general-takiff}
Now we assume that  \(\g=\osp\), with its standard homogeneous basis
\(x,y,e,f,h\), so that
\[
 \g_{\bar1}=\C x\oplus\C y,
 \qquad\g_{\bar0}=\C e\oplus\C f\oplus\C h.
\]
The defining relations are
\[
\begin{aligned}
 [x,x]&=2e,& [x,y]&=h,& [y,y]&=-2f,\\
 [h,x]&=x,& [h,y]&=-y,& [e,x]&=0,& [f,y]&=0,\\
 [f,x]&=-y,& [e,y]&=-x,\\
 [h,e]&=2e,& [h,f]&=-2f,& [e,f]&=h.
\end{aligned}
\]
 We fix
the even nondegenerate supersymmetric invariant bilinear form as
\[
 (x,y)=2,\qquad(y,x)=-2,
 \qquad(e,f)=(f,e)=1,\qquad(h,h)=2.
\]
Under the bilinear form,  we have $h^{\vee}=\frac32$.

Consider the Casimir operator $\Omega$ of $\gtilde$, which can be written explicitly as
\[
\begin{aligned}
 \Omega={}&(2K+3)\,d+y(0)x(0)+2f(0)e(0)
       +\tfrac12h(0)\bigl(h(0)+1\bigr)\\
 &-\sum_{n\ge1}x(-n)y(n)+\sum_{n\ge1}y(-n)x(n)\\
 &+2\sum_{n\ge1}\bigl(e(-n)f(n)+f(-n)e(n)\bigr)
       +\sum_{n\ge1}h(-n)h(n).
\end{aligned}
\]
The action of $\Omega$ is well-defined on any smooth $\gtilde$-module, and also on any smooth $\ghat$-module of level $-\frac{3}{2}$. Moreover, it is well known that if the action of $\Omega$ is well-defined on a $\gtilde$-module (respectively a $\ghat$-module of level $-\frac{3}{2}$), then it commutes with the action of $U(\gtilde)$ (respectively $U(\ghat)$).

If $\kappa\neq -\frac{3}{2}$, then
\[
\omega=\frac{1}{2\kappa+3}\Bigl(
  -\tfrac12 x(-1)y(-1)+\tfrac12 y(-1)x(-1)
+e(-1)f(-1)+f(-1)e(-1)+\tfrac12 h(-1)^2
\Bigr)\mathbf{1}
\]
is the conformal vector in $V^{\kappa}(\g)$. Suppose $\kappa=-\frac{3}{2}$. Denote
\[
\tau=\Bigl(
  -\tfrac12 x(-1)y(-1)+\tfrac12 y(-1)x(-1)
+e(-1)f(-1)+f(-1)e(-1)+\tfrac12 h(-1)^2
\Bigr)\mathbf{1}.
\]
Then
\[
Y(\tau,z)=T(z)=\sum_{n\in \Z}T(n)z^{-n-2},
\]
where the operators $T(n)$ act by pointwise finite sums on smooth modules and satisfy
\begin{equation}\label{com-for}
    [T(n),a(m)]=0, \ m,n\in \Z.
\end{equation}

In particular, at the critical level every $T(n)$ commutes with the action of $U(\ghat)$. Explicitly,
for \(n\in\Z\),
\begin{equation}\label{eq:sugawara-operators}
\begin{aligned}
 T(n)=\sum_{m<0}\Bigl(&-\tfrac12x(m)y(n-m)+\tfrac12y(m)x(n-m)\\
 &+e(m)f(n-m)+f(m)e(n-m)+\tfrac12h(m)h(n-m)\Bigr)\\
 +\sum_{m\ge0}\Bigl(&\tfrac12y(n-m)x(m)-\tfrac12x(n-m)y(m)\\
 &+f(n-m)e(m)+e(n-m)f(m)+\tfrac12h(n-m)h(m)\Bigr).
\end{aligned}
\end{equation}

Now we define our modules.
For $N_1,N_2,N_3,N_4\in\Z$, let $S(N_1,N_2,N_3,N_4)$ be the
subspace of $\ghat$ spanned by $K$ and the elements
\[
 h(n_0),\ x(n_1),\ y(n_2),\ e(n_3),\ f(n_4),
\]
where $n_0\ge0$ and $n_i>N_i$ for $1\le i\le4$.

\begin{lemma}\label{lem:four-cutoff-closure}
Let $S=S(N_1,N_2,N_3,N_4)$ with $\min(N_1+N_2,N_3+N_4)\ge-1$. The space $S$ is a Lie subsuperalgebra of $\ghat$ if and only if
\begin{equation}\label{eq:four-cutoff-closure}
\begin{gathered}
 N_3\le2N_1+1,\qquad N_4\le2N_2+1,\\
 N_1\le N_2+N_3+1,\qquad N_2\le N_1+N_4+1.
\end{gathered}
\end{equation}
\end{lemma}

If  $\varphi:S\to\C_{\bar0}$ is an even Lie superalgebra homomorphism and
$\C_\varphi$ is the corresponding one-dimensional even $S$-module,
then we have the induced modules \(
\Mhat(\varphi)\) and \(\Mtilde(\varphi)\).
\begin{proposition}\label{prop:balanced-cutoffs}\label{rem:balanced-cutoffs}
Let $S=S(N_1,N_2,N_3,N_4)$ with $\min(N_1+N_2,N_3+N_4)\geq -1$ satisfy
\eqref{eq:four-cutoff-closure}.
If $N_1+N_2\ne N_3+N_4$, then $\Mhat(\varphi)$ is reducible for every
even Lie superalgebra homomorphism $\varphi:S\to\C_{\bar0}$.
\end{proposition}
\begin{proof}
Let $N=\min(N_1+N_2,N_3+N_4)+1\geq 0$. Set
\[
\begin{aligned}
 N'_1&=\min\left\{N_1,\left\lfloor\frac{N_3+N}{2}\right\rfloor\right\},
 & N'_2&=N-1-N'_1,\\
 N'_3&=N_3, & N'_4&=N-1-N_3.
\end{aligned}
\]
We first deduce that $N'_i\le N_i$ for $1\le i\le4$. This is immediate for $i=1,3,4$, since $N-1\le N_3+N_4$.
For $i=2$, the inequalities
\[
 N-1\le N_1+N_2,\qquad N-1\le N_3+N_4\le N_3+2N_2+1
\]
give, respectively,
\[
 N-1-N_2\le N_1,\qquad
 N-1-N_2\le\left\lfloor\frac{N_3+N}{2}\right\rfloor.
\]
Hence $N'_1\ge N-1-N_2$, and therefore $N'_2\le N_2$.

Next, $N_3\le2N_1+1$ and $N\geq0$ imply
\[
 \left\lfloor\frac{N_3}{2}\right\rfloor\le N_1,\qquad
 \left\lfloor\frac{N_3}{2}\right\rfloor\le\left\lfloor\frac{N_3+N}{2}\right\rfloor.
\]
Thus $N'_1\ge\lfloor N_3/2\rfloor$. Together with the definition of $N'_1$, this yields
\[
 N_3\le 2N'_1+1\le N_3+N+1.
\]
Since $N'_1+N'_2=N'_3+N'_4=N-1$, the preceding inequalities give \eqref{eq:four-cutoff-closure} for the primed indices. Thus
$S':=S(N'_1,N'_2,N'_3,N'_4)$ is a Lie subsuperalgebra containing $S$.
If $N_1+N_2=N_3+N_4=N-1$, then $N'_3=N_3$ and $N'_4=N-1-N_3=N_4$.
Moreover, $N_3+N=N_3+N_1+N_2+1\ge 2N_1$ by \eqref{eq:four-cutoff-closure}, so the definition of $N'_1$ gives $N'_1=N_1$.
Therefore $N'_2=N-1-N'_1=N-1-N_1=N_2$, and hence $S'=S$.
Otherwise, if $N_1+N_2\ne N_3+N_4$, then $N'_i<N_i$ for at least one $i$, so that $S\subsetneq S'$.

For any even Lie superalgebra homomorphism $\varphi:S\longrightarrow\C_{\bar0}$, we have $\varphi(g)=0$ for every root vector $g$ in $S$ and $\varphi(h(j))=0$ for $j\ge N+1$.
Define an even Lie superalgebra homomorphism $\varphi':S'\longrightarrow\C_{\bar0}$ by $\varphi'|_S=\varphi$.

Let $u$ and $u'$ be the cyclic vectors of $\Mhat(\varphi)$ and $\Mhat(\varphi')$, respectively. Since $gu'=\varphi'(g)u'=\varphi(g)u'$ for all $g\in S$, we have the surjection
\[
 \Mhat(\varphi)\longrightarrow\Mhat(\varphi'),\qquad u\longmapsto u'.
\]
Choose a root vector $z\in S'\setminus S$. By the super-PBW theorem, $zu\ne0$, whereas its image is $zu'=0$.
Hence the kernel is a nonzero proper submodule.
\end{proof}

From now on, we assume $N_1+N_2=N_3+N_4\ge0$. Set
\[
 N=N_1+N_2+1\ge1,\qquad r=\frac{2N_1+1-N_3}{2}\in\tfrac12\Z.
\]
Since $N_1+N_2=N_3+N_4=N-1$, we have
\[
 N_3=2N_1-2r+1,\qquad N_4=N_2-N_1+2r-1.
\]
The conditions in \eqref{eq:four-cutoff-closure} are therefore
equivalent to $0\le2r\le N+1$. Accordingly, we call
$(N_1,N_2,r)$ \emph{admissible} if
\[
 N_1,N_2\in\Z,\ N=N_1+N_2+1\ge1,\
 r\in\tfrac12\Z,\
 0\le2r\le N+1,
\]
and define
\begin{equation}\label{eq:S-definition}
 S_{(N_1,N_2,r)}=S(N_1,N_2,2N_1-2r+1,N_2-N_1+2r-1).
\end{equation}
Thus $S_{(N_1,N_2,r)}$ is a Lie subsuperalgebra of $\ghat$, with
$N_1+N_2=N_3+N_4=N-1$. We denote the induced modules by
$\Mhat(\varphi_{N_1,N_2,r})$ and $\Mtilde(\varphi_{N_1,N_2,r})$, for any even Lie superalgebra homomorphism $\varphi:S_{(N_1,N_2,r)}\rightarrow\C_{\bar0}$.
An element $w\in \Mhat(\varphi_{N_1,N_2,r})$ is a \textbf{singular vector} of weight $\lambda\in \C$ if
\(h(0)w=\lambda w\) and
\begin{align*}
 &x(N_1+i)w=y(N_2+i)w=(h(i)-\varphi(h(i)))w=0,\\
& e(2N_1-2r+1+i)w=f(N_2-N_1+2r-1+i)w=0,
\end{align*}
for any \(i\in\Z_{>0}\). In particular, $u$ is a singular vector of weight $\varphi(h(0))$.
\begin{remark}
    If $\Mhat(\varphi_{N_1,N_2,r})\cong \Mhat(\varphi'_{N_1,N_2,r}) $, then $\varphi_{N_1,N_2,r}=\varphi'_{N_1,N_2,r}$.
\end{remark}

Fix $N\ge 1$. For $q\in\Z_{\ge 0}$ and $\varepsilon\in\{0,1\}$
with $2q+\varepsilon\le N+1$, take the normalized admissible triple
$(N_1,N_2,r)$ given by
\[
  N_1=q+\varepsilon-1,\qquad
  N_2=N-q-\varepsilon,\qquad
  r=q+\frac{\varepsilon}{2}.
\]
 Note that
\(
  \g\otimes t^{N+1}\C[t]
  \subseteq S_{(N_1,N_2,r)}
  \subseteq \ghat_{\ge 0}.
\)
Let $\pi_N\colon\ghat_{\ge 0}\to\mathcal T_N(\g)$ be the canonical
projection. We define the Takiff subsuperalgebra
\[
  \mathfrak p_N^{(r)}=\pi_N\bigl(S_{(N_1,N_2,r)}\bigr).
\]
In the Takiff quotient we write $\overline{a(j)}$ for the image of
$a\otimes t^j$. Thus $\mathfrak p_N^{(r)}$ is spanned by $\overline{h(j)}$ for $0\le j\le N$ and
\[
\begin{aligned}
 \overline{x(j)}&\quad(q+\varepsilon\le j\le N),&
 \overline{y(j)}&\quad(N+1-q-\varepsilon\le j\le N),\\
 \overline{e(j)}&\quad(\varepsilon\le j\le N),&
 \overline{f(j)}&\quad(N+1-\varepsilon\le j\le N).
\end{aligned}
\]

Let $\psi:\mathcal T_N(\g)^0\to\C_{\bar0}$ be an even Lie superalgebra homomorphism
and set $\lambda_j=\psi(\overline{h(j)})$ for $0\le j\le N$.
Extending $\psi$ by zero on the root vectors in $\mathfrak p_N^{(r)}$ defines an even
Lie superalgebra homomorphism on $\mathfrak p_N^{(r)}$.
Let $\C_\psi$ be the corresponding one-dimensional  even module,
and set
\[
 W_N^{(r)}(\psi)
 =U(\mathcal T_N(\g))\otimes_{U(\mathfrak p_N^{(r)})}\C_\psi.
\]
Its canonical generator is $u=1\otimes1$.

{\color{black}
\begin{lemma}\label{lem:osp-takiff-degenerate}
If $\lambda_N=0$, then $W_N^{(r)}(\psi)$ contains a nonzero proper submodule.
\end{lemma}
\begin{proof}
Write $\mathfrak p=\mathfrak p_N^{(r)}$ and set
\[
 z=\begin{cases}
 \overline{y(N)},&q=\varepsilon=0,\\
 \overline{e(0)},&q=0,\ \varepsilon=1,\\
 \overline{x(q+\varepsilon-1)},&q\ge1.
 \end{cases}
\]
In each case $z\notin\mathfrak p$, and the defining relations show that
$\mathfrak p'=\mathfrak p\oplus\C z$ is a Lie subsuperalgebra of
$\mathcal T_N(\g)$. Since $\lambda_N=0$, $\psi$ extends to an
even Lie superalgebra homomorphism $\psi':\mathfrak p'\to\C_{\bar0}$ by setting $\psi'(z)=0$.
The universal property of induction gives a surjection
\[
 W_N^{(r)}(\psi)\longrightarrow
 U(\mathcal T_N(\g))\otimes_{U(\mathfrak p')}\C_{\psi'}.
\]
The super-PBW theorem gives $zu\ne0$.
Since $\psi'(z)=0$, the submodule generated by $zu$ lies in the kernel and
is therefore nonzero and proper.
\end{proof}
}

Regard $W_N^{(r)}(\psi)$ as a $\ghat_{\ge0}$-module by pulling back
its $\mathcal T_N(\g)$-action along
$\pi_N|_{\g\otimes\C[t]}$ and letting $K$ act as multiplication by $\kappa$.

Fix $\kappa\in\C$ and define
the even Lie superalgebra homomorphism $
\varphi:S_{(N_1,N_2,r)}\longrightarrow\C_{\bar0}$ by
$$\varphi(K)=\kappa,\qquad
\varphi(g)=\psi(\pi_N(g))
\quad\text{for }g\in S_{(N_1,N_2,r)}\cap(\g\otimes\C[t]).
$$
 Similarly for the proof of Lemma~2.2, we obtain an even
isomorphism of $\ghat$-modules
\begin{equation}\label{eq:osp-takiff-induction}
\Mhat(\varphi)
  \cong U(\ghat)\otimes_{U(\ghat_{\ge0})}W_N^{(r)}(\psi).
\end{equation}

For each integer $m$, let $\psi^{[m]}:\mathcal T_N(\g)^0
\to\C_{\bar0}$ be the even Lie superalgebra homomorphism determined by
\[
 \psi^{[m]}(\overline{h(j)})=\lambda_j+m\delta_{j,0}
 \qquad(0\le j\le N).
\]
Indeed, $\psi^{[0]}=\psi$ and
$(\psi^{[m]})^{[n]}=\psi^{[m+n]}$ for $m,n\in\Z$.

For any $\mathcal T_N(\g)$-module $M$, we define another module $\Pi M=(\Pi M)_0\oplus (\Pi M)_1$
by parity reversal: as vector spaces $(\Pi M)_{\bar 0}=\Pi M_{\bar 1}=\{\Pi v\ |\ v\in M_{\bar 1}\}$ and
$(\Pi M)_{\bar 1}=\Pi M_{\bar 0}=\{\Pi v\ |\ v\in M_{\bar 0}\}$ subject to the following module action
\[
 a(\Pi v)=(-1)^{|a|}\Pi(av)\qquad(a\in \mathcal T_N(\g)\text{ homogeneous}).
\]

\begin{proposition}\label{prop:osp-takiff-odd-cutoff}
Suppose $\lambda_N\ne0$ and $r=q+\varepsilon/2$. There is an even
isomorphism of $\mathcal T_N(\g)$-modules
\[
 W_N^{(q+\varepsilon/2)}(\psi)
 \cong \Pi^q W_N^{(\varepsilon/2)}(\psi^{[q]}).
\]
\end{proposition}

\begin{proof}
The case $q=0$ is immediate. For $q\ge1$, we first construct an
isomorphism from $W_N^{(r)}(\psi)$ to $\Pi W_N^{(r-1)}(\psi^{[1]})$.
Let $u$ and $u'$ be the even cyclic vectors of $W_N^{(r)}(\psi)$ and $W_N^{(r-1)}(\psi^{[1]})$, respectively. Set
\[
w=\overline{x(q+\varepsilon-1)}u, \quad w'=\overline{y(N+1-q-\varepsilon)}u'.
\]
It is straightforward to check that
$gw'=\psi(g)w'$ for all $g\in \mathfrak p_N^{(r)}$. Moreover
$\overline{x(q+\varepsilon-1)}w'=\overline{h(N)}u'=\lambda_Nu'\neq 0$, so $w'$ is
a cyclic generator. By the universal property,  we have
the following even
surjective homomorphism
\[
\begin{aligned}
 W_N^{(r)}(\psi)&\longrightarrow\Pi W_N^{(r-1)}(\psi^{[1]}),
 &u&\longmapsto\Pi w'.
\end{aligned}
\]
 Similarly,  we also have the even
surjective homomorphism
\[
\begin{aligned}
 \Pi W_N^{(r-1)}(\psi^{[1]})&\longrightarrow W_N^{(r)}(\psi),
 &\Pi u'&\longmapsto w.
\end{aligned}
\]
This shows that $W_N^{(r)}(\psi)\cong  \Pi W_N^{(r-1)}(\psi^{[1]})$, since $\lambda_N\neq 0$.
By induction, we have $W_N^{(q+\varepsilon/2)}(\psi)\cong \Pi^{q} W_N^{(\varepsilon/{2})}(\psi^{[q]})$, as desired.
\end{proof}

\section{Irreducibility and isomorphism}\label{sec:core}
From now on we will always assume that  $\ghat=\widehat{\mathfrak{osp}}(1|2)$ and
$\gtilde=\widetilde{\mathfrak{osp}}(1|2)$.
\subsection{Reduction to the standard triples}\label{subsec:standardization}
Fix an admissible triple $(N_1,N_2,q+\frac{\varepsilon}{2})$ with $\ q\in\Z_{\geq 0}, \ \varepsilon\in \{0,1\}$ and an even Lie superalgebra homomorphism
$\varphi=\varphi_{N_1,N_2,q+\frac{\varepsilon}{2}}:S_{(N_1,N_2,q+\frac{\varepsilon}{2})}\to\C_{\bar0}$.  In order to determine the irreducibility of the $\ghat$-module $\Mhat(\varphi_{N_1,N_2,q+\frac{\varepsilon}{2}})$ and the $\gtilde$-module $\Mtilde(\varphi_{N_1,N_2,q+\frac{\varepsilon}{2}})$, we first reduce the problem to the standard case.

For any $\ghat$-module $M$ and any even automorphism $\alpha$ of $\ghat$,
let $M^\alpha$ denote the twist with action $a\cdot v=\alpha(a)v$ for $a\in\ghat$ and $v\in M$.

For any  $i\in\Z$, set
\[
\begin{aligned}
\sigma_i(x(n))&=x(n+i),&\sigma_i(y(n))&=y(n-i),\\ \sigma_i(e(n))&=e(n+2i),&\sigma_i(f(n))&=f(n-2i),\\
\sigma_i(h(n))&=h(n)+2i\delta_{n,0}K,&\sigma_i(K)&=K,
\end{aligned}
\]
for $n\in\Z$. It is clear that $\sigma_i\sigma_{i'}=\sigma_{i+i'}$.

Now it is clear to see that \(\Mhat(\varphi_{N_1,N_2,q+\frac{\varepsilon}{2}})^{\sigma_i}\cong\Mhat(\varphi_{N_1-i,N_2+i,q+\frac{\varepsilon}{2}})
\), where  $\varphi_{N_1-i,N_2+i,q+\frac{\varepsilon}{2}}=\varphi_{N_1,N_2,q+\frac{\varepsilon}{2}}\sigma_{i}\mid_{ S_{(N_1-i,N_2+i,q+\frac{\varepsilon}{2})}}$ is a Lie superalgebra homomorphism from $S_{(N_1-i,N_2+i,q+\frac{\varepsilon}{2})}$ to $\C_{\bar0}$.
 Note that $\varphi_{N_1-i,N_2+i,q+\frac{\varepsilon}{2}}(h(N_1+N_2+1))=\varphi_{N_1,N_2,q+\frac{\varepsilon}{2}}(h(N_1+N_2+1))$ and $\varphi_{N_1-i,N_2+i,q+\frac{\varepsilon}{2}}(K)=\varphi_{N_1,N_2,q+\frac{\varepsilon}{2}}(K)$. In particular, we have
 \begin{align}\label{eq:spectral-reduction}
\Mhat(\varphi_{N_1,N_2,q+\frac{\varepsilon}{2}})^{\sigma_{N_1-q-\varepsilon+1}}\cong\Mhat(\varphi_{q+\varepsilon-1,N_1+N_2-q-\varepsilon+1,q+\frac{\varepsilon}{2}}).
\end{align}

\begin{lemma}\label{lem:degenerate-reducibility}
If $\varphi(h(N))=0$, then $\Mhat(\varphi_{N_1,N_2,r})$ is reducible.
\end{lemma}
\begin{proof}
The assertion follows from Lemma~\ref{lem:osp-takiff-degenerate}, the isomorphisms \eqref{eq:osp-takiff-induction} and \eqref{eq:spectral-reduction}, and the super-PBW theorem.
\end{proof}

For $\varphi_{N_1,N_2,q+\frac{\varepsilon}{2}}(h(N_1+N_2+1))\ne0$, applying induction  to
Proposition~\ref{prop:osp-takiff-odd-cutoff} and using
\eqref{eq:osp-takiff-induction} yields the even isomorphism
\begin{equation}\label{eq:normalized-affine-reduction}
\Mhat(\varphi_{q+\varepsilon-1,N-q-\varepsilon,r})
 \cong
\Pi^q\Mhat(\varphi^{[q]}_{\varepsilon-1,N-\varepsilon,\varepsilon/2}),
\end{equation}
where the even Lie superalgebra homomorphism  $\varphi^{[q]}: S_{(\varepsilon-1,N-\varepsilon, \varepsilon/2)}\longrightarrow \C_{\bar 0}$ is determined by
\[
 \varphi^{[q]}(K)=\varphi(K),\qquad
 {\varphi^{[q]}(h(j))=\varphi(h(j))+q\delta_{j,0}}\quad(0\le j\le N).
\]
Thus it suffices to study the standard modules
$\Mhat(\varphi_{\varepsilon-1,N-\varepsilon,\varepsilon/2})$.

\subsection{Singular vectors in the standard modules}\label{subsec:standard-singular}
In this subsection we consider the case  $N_1=\varepsilon-1, N_2=N-\varepsilon\geq 0$ and $r=\varepsilon/2, \varepsilon\in \{0,1\}$.
Throughout this subsection and the next two, we abbreviate
\[
 S=S_{(\varepsilon-1,N-\varepsilon,\varepsilon/2)},\qquad
 \varphi=\varphi_{\varepsilon-1,N-\varepsilon,\varepsilon/2},\qquad
 \Mhat=\Mhat(\varphi).
\]
Write $u=1\otimes1$ for the canonical generator of $\Mhat$. In particular, we have  $h(n)u=\varphi(h(n))u$ for all $n\in \Z_{\geq 0}$, $x(n)u=e(n)u=0$ for all $n>\varepsilon-1$, and $y(n)u=f(n)u=0$ for all $n>N-\varepsilon$. Particularly, $h(n)u=0$ for all $n>N$.

For any  $m\in\Z$, let $\Gamma_m^{\bar0}$ be the set of tuples
$\gamma=(m_1,\ldots,m_k)$ with $k\in\Z_{\ge0}$ satisfying
$$m_i\in \Z, \quad m_1\le\cdots\le m_k\le m,$$
and let $\Gamma_m^{\bar1}\subseteq\Gamma_m^{\bar0}$
be the subset of strictly increasing tuples.  Here we use the convention that
$\gamma=\emptytuple$ for $k=0$ above. The \emph{length}, \emph{height}, and \textbf{true height} of $\gamma=(m_1,\ldots,m_k)$ are
\[
\ell(\gamma)=k,\qquad\htf(\gamma)=\sum_{i=1}^k m_i,\qquad
 \Ht(\gamma)=N\ell(\gamma)-\htf(\gamma);
\]
all three vanish for $\gamma=\emptytuple$.

For any  $a\in\g_{\bar i}$ and
$\gamma\in\Gamma_m^{\bar i}$, where $i\in\{0,1\}$, set
\[
 a(\gamma)=a(m_1)\cdots a(m_k)\in U(\ghat),
\]
and $ a(\emptytuple)=1$.
Note the difference between $a(\emptytuple)=1$ and $a(0)$.

Let $\Gamma$ be the set of quintuples
$\gamma=(\gamma_e,\gamma_x,\gamma_h,\gamma_y,\gamma_f)$ with
\[
 \gamma_x\in\Gamma_{\varepsilon-1}^{\bar1},\quad
 \gamma_y\in\Gamma_{N-\varepsilon}^{\bar1},\quad
 \gamma_e\in\Gamma_{\varepsilon-1}^{\bar0},\quad
 \gamma_h\in\Gamma_{-1}^{\bar0},\quad
 \gamma_f\in\Gamma_{N-\varepsilon}^{\bar0}.
\]
We extend $\htf$, $\ell$ and $\Ht$ to these quintuples by summing over the
five components. It is clear that $\Ht(\gamma)=N\ell(\gamma)-\htf(\gamma)\ge0$
for all $\gamma\in\Gamma$.

For any $\gamma\in\Gamma$, write
\[
X(\gamma)=e(\gamma_e)x(\gamma_x)h(\gamma_h)y(\gamma_y)f(\gamma_f).
\]
We also denote the quintuple of empty tuples by $\zeroindex$, so that
$X(\zeroindex)=1$.
 By the super-PBW theorem, $\{X(\gamma)u\mid \gamma\in\Gamma\}$ is a basis of
$\Mhat$.

For any nonzero $w=\sum_{\gamma\in\Gamma}c_\gamma X(\gamma)u\in\Mhat$ with only finitely many nonzero $c_\gamma\in\C$,
we set
\begin{align*}
\Ht(w)&=\max\{\Ht(\gamma)\mid  \gamma\in\Gamma,\  c_\gamma\ne0\},\\
\ell(w)&=\max\{\ell(\gamma)\mid  \gamma\in\Gamma,\  c_\gamma\ne0\},
\end{align*}
called the true height and length of $w$, respectively.

For  any $H,l\in\Z_{\ge0}$, we denote
\[
\begin{aligned}
 J(H,l)&=\{\gamma\in\Gamma\mid \Ht(\gamma)<H\text{ or }\Ht(\gamma)=H\text{ and }\ell(\gamma)\ge l\},\\
 J'(H,l)&=\{\gamma\in\Gamma\mid \Ht(\gamma)<H\text{ or }\Ht(\gamma)=H\text{ and }\ell(\gamma)>l\},\\
 \bar J(H,l)&=\{\gamma\in\Gamma\mid \Ht(\gamma)=H,\ \ell(\gamma)=l\}.
\end{aligned}
\]
We also set
\[
 \Mhat(H,l)=\sum_{\gamma\in J(H,l)}\C X(\gamma)u,\ \text{and}\
 \Mhat'(H,l)=\sum_{\gamma\in J'(H,l)}\C X(\gamma)u.
\]
Recall that a vector $w\in\Mhat$ is singular of weight
$\lambda\in\C$ if $h(0)w=\lambda w$, and for each $i\in\Z_{>0}$,
\begin{align*}
 x(\varepsilon-1+i)w &= e(\varepsilon-1+i)w = 0,\\
 y(N-\varepsilon+i)w &= f(N-\varepsilon+i)w = (h(i)-\varphi(h(i)))w=0.
\end{align*}

For any $\gamma\in\Gamma$, $n\in\Z$ and
$a\in\{x,y,e,f,h\}$, the super Leibniz rule and PBW reordering give
\begin{equation}\label{eq:pbw-three-sums}
\begin{aligned}
 [a(n),X(\gamma)]u\in{}&
 \sum_{\gamma'\in I_1(\gamma,n)}\C X(\gamma')u
 +\sum_{i=0}^{N}\sum_{\gamma''\in I_2(\gamma,n,i)}\C X(\gamma'')h(i)u\\
 &+\sum_{\gamma'''\in I_3(\gamma,n)}\C X(\gamma''')Ku,
\end{aligned}
\end{equation}
where
\[
\begin{aligned}
 I_1(\gamma,n)&=\{\gamma'\in\Gamma\mid \ell(\gamma')\le\ell(\gamma),\
\htf(\gamma')=\htf(\gamma)+n\},\\
 I_2(\gamma,n,i)&=\left\{\gamma''\in\Gamma\mid
\begin{array}{l}                \ell(\gamma'')\le\ell(\gamma)-1,\\
\htf(\gamma'')+i=\htf(\gamma)+n
\end{array}\right\},\\
 I_3(\gamma,n)&=\{\gamma'''\in\Gamma\mid \ell(\gamma''')\le\ell(\gamma)-1,\
\htf(\gamma''')=\htf(\gamma)+n\}.
\end{aligned}
\]

\begin{lemma}\label{lem:height-accounting}
Let $N\ge1$ be as fixed above, $a\in\{x,y,e,f,h\}$, $n\in\Z$ and $\gamma\in\Gamma$.
For $\gamma'\in I_1(\gamma,n)$, $\gamma''\in I_2(\gamma,n,i)$ and
$\gamma'''\in I_3(\gamma,n)$, respectively, we have the following identities.
\begin{equation}\label{eq:height-accounting}
\begin{aligned}
 \Ht(\gamma')&=\Ht(\gamma)-n-Np,&
 p&=\ell(\gamma)-\ell(\gamma')\ge0,\\
 \Ht(\gamma'')&=\Ht(\gamma)-n-Np+i,&
 p&=\ell(\gamma)-\ell(\gamma'')\ge1,\quad0\le i\le N,\\
 \Ht(\gamma''')&=\Ht(\gamma)-n-Np,&
 p&=\ell(\gamma)-\ell(\gamma''')\ge1.
\end{aligned}
\end{equation}
In particular, if $[a(n),X(\gamma)]u\ne0$, then
$\Ht([a(n),X(\gamma)]u)\le\Ht(\gamma)-n$.

\end{lemma}

Let $w\in\Mhat$ be
 a nonzero singular vector. Clearly, there exist $H,l\in\Z_{\geq 0}$ such that
\begin{equation}\label{eq:leading-expansion}
 w=\sum_{\gamma\in J(H,l)}c_\gamma X(\gamma)u,\qquad
 c_\gamma\ne0\text{ for some }\gamma\in\bar J(H,l).
\end{equation}

\begin{lemma}\label{lem:root-annihilator-symbol}
Assume $\varphi(h(N))\ne0$.  If $c_{\gamma}\neq 0$ for $\gamma\in \bar J(H,l)$, then
\[
\gamma_x=\gamma_y=\gamma_e=\gamma_f=\emptytuple.
\]
\end{lemma}
\begin{proof}
Fix $\gamma\in\bar J(H,l) $ with $c_{\gamma}\neq 0$.
If $l=0$, then all components of $\gamma$ are empty.

Suppose $l>0$.  Assume that $\gamma_{a}\neq \emptytuple$ for some $a\in \{x,y,e,f\}$.

First, suppose that $\gamma_{x}=(m_1,\ldots, m_{k})\neq \emptytuple$ for some $m_1,\ldots, m_{k}\in\Z, \ k\in\Z_{>0}$. Set $\bar{\gamma}_{x}=(m_1,\ldots,m_{k-1})\in \Gamma_{\varepsilon-1}^{\bar{1}}$ and $\bar{\gamma}=(\gamma_e,\bar{\gamma}_x,\gamma_h,\gamma_y,\gamma_f)\in \Gamma$. It is clear that $\Ht(\bar{\gamma})=H-N+m_{k}$ and   $\ell(\bar{\gamma})=l-1$.

Applying $y(N-m_{k})$ to $w$, we have
\begin{equation}\label{eq:singular-vector-expansion}
\begin{aligned}
 0=y(N-m_k)w&=\sum_{\eta\in J(H,l)}c_{\eta}y(N-m_{k})X(\eta)u\\
&=\sum_{\eta\in J(H,l)}c_{\eta}[y(N-m_{k}),X(\eta)]u.
\end{aligned}
\end{equation}
We apply \eqref{eq:pbw-three-sums} to each commutator in \eqref{eq:singular-vector-expansion}.
If $\eta'\in I_{1}(\eta, N-m_{k})$, let $p=\ell(\eta)-\ell(\eta')\in\Z_{\geq 0}$. Then we have
\begin{align*}
   \Ht(\eta')&=\Ht(\eta)-N+m_{k}-Np\\
   &\leq H-N+m_{k}-Np\leq \Ht(\bar{\gamma}).
\end{align*}
Thus $\Ht(\eta')=\Ht(\bar{\gamma})$ if and only if $\Ht(\eta)=H$ and $p=0$. If $\eta'=\bar{\gamma}$, then  $\Ht(\eta)=H$ and $\ell(\eta)=\ell(\eta')=\ell(\bar{\gamma})=l-1$.  This contradicts $\eta\in J(H,l)$.

If $\eta'''\in I_{3}(\eta, N-m_{k})$, let $p=\ell(\eta)-\ell(\eta''')\in\Z_{> 0}$. Then we have
\begin{align*}
   \Ht(\eta''')&=\Ht(\eta)-N+m_{k}-Np\\
   &\leq H-N+m_{k}-Np<H-N+m_{k}=\Ht(\bar{\gamma}).
\end{align*}
These terms do not contribute to the coefficient of $X(\bar\gamma)u$.

If $\eta''\in I_2(\eta,N-m_k,n)$ for some $0\le n\le N$, let $p=\ell(\eta)-\ell(\eta'')\ge1$. Then
\begin{align*}
 \Ht(\eta'')&=\Ht(\eta)-N+m_k-Np+n\\
 &\le H-N+m_k-Np+n\le\Ht(\bar\gamma).
\end{align*}
Equality holds throughout if and only if $\Ht(\eta)=H$, $p=1$ and $n=N$.
If $\eta''=\bar\gamma$, then $\ell(\eta)=\ell(\eta'')+1=\ell(\bar\gamma)+1=l$.
Write $\eta_x=(m'_1,\ldots,m'_{k'})$. To obtain $X(\bar\gamma)h(N)u$, the bracket with $y(N-m_k)$ must remove an $x(m'_i)$ with $m'_i=m_k$, leaving $\eta_a=\gamma_a$ for $a\ne x$ and
\[
 (m'_1,\ldots,\widehat{m'_i},\ldots,m'_{k'})=\bar\gamma_x.
\]
Since both $\eta_x$ and $\gamma_x$ are strictly increasing, $i=k=k'$ and $\eta_x=\gamma_x$. Thus $\eta=\gamma$.

Modulo the span of $X(\eta)u$ for $\eta\ne\bar\gamma$, we therefore have
\[
\begin{aligned}
 y(N-m_k)w &\equiv c_\gamma[y(N-m_k),X(\gamma)]u\\
 &\equiv (-1)^{k-1}c_\gamma e(\gamma_e)x(\bar\gamma_x)
       [y(N-m_k),x(m_k)]h(\gamma_h)y(\gamma_y)f(\gamma_f)u\\
 &\equiv (-1)^{k-1}c_\gamma\varphi(h(N))X(\bar\gamma)u .
\end{aligned}
\]
This nonzero coefficient contradicts the fact that $w$ is a singular vector. Thus $\gamma_x=\emptytuple$. Similarly, $\gamma_a=\emptytuple$ for $a\in\{y,e,f\}$.
\end{proof}

For $\varphi(h(N))\ne0$, let $w$ be a nonzero singular vector of weight $\lambda$.
Lemma~\ref{lem:root-annihilator-symbol} implies that $w$ is even and $\lambda =\varphi(h(0))$.

{\color{black}
For the fixed standard triple $(\varepsilon-1,N-\varepsilon,\varepsilon/2)$, let $\varphi,\varphi'\colon S\to\C_{\bar0}$ be even Lie superalgebra homomorphisms.
\begin{corollary}\label{cor:fixed-homomorphism}
Suppose that $\varphi(h(N))\ne0$. Then $\Mhat(\varphi)\cong\Mhat(\varphi')$
if and only if $\varphi=\varphi'$.
\end{corollary}
\begin{proof}
Let $w$ be the image of $u$ under an isomorphism
$\Mhat(\varphi)\to\Mhat(\varphi')$. For $j>0$, we have
\[
 (h(j)-\varphi'(h(j)))w=(\varphi(h(j))-\varphi'(h(j)))w.
\]
By Lemma~\ref{lem:height-accounting}, the left-hand side, if nonzero,
has true height at most $\Ht(w)-j<\Ht(w)$.
Hence $\varphi(h(j))=\varphi'(h(j))$ for all $j>0$.
Thus $w$ is a singular vector of weight $\varphi(h(0))$.
Since $\varphi'(h(N))=\varphi(h(N))\ne0$, Lemma~\ref{lem:root-annihilator-symbol}
gives $\varphi(h(0))=\varphi'(h(0))$. As $\varphi(K)=\varphi'(K)$,
we have $\varphi=\varphi'$. The converse is clear.
\end{proof}
}

For a finite sequence $(m_1,\ldots,m_k)$ of integers, let
$\overrightarrow{(m_1,\ldots,m_k)}$ denote its rearrangement in
nondecreasing order. Let $\gamma,\gamma'\in\Gamma$, and for
$a\in\{e,x,h,y,f\}$ write
\[
 \gamma_a=(m_1,\ldots,m_p),\qquad \gamma'_a=(m'_1,\ldots,m'_q)
\]
for the indices of the $a$-factors of $X(\gamma)$ and $X(\gamma')$.
Suppose that $\gamma_x,\gamma'_x$ have no common entry and
$\gamma_y,\gamma'_y$ have no common entry. Then we define
$\gamma\bowtie\gamma'\in\Gamma$ by
\[
 (\gamma\bowtie\gamma')_a=
 \overrightarrow{(m_1,\ldots,m_p,m'_1,\ldots,m'_q)},
 \qquad a\in\{e,x,h,y,f\}.
\]

\begin{lemma}\label{lem:pbw-product}
 Let $\gamma,\gamma'\in\Gamma$ and set
\[
 L=\ell(\gamma)+\ell(\gamma'),\qquad H=\Ht(\gamma)+\Ht(\gamma').
\]

If $\gamma_x,\gamma'_x$ or $\gamma_y,\gamma'_y$ have a common entry, then
\begin{equation}\label{eq:pbw-product2}
X(\gamma)X(\gamma')u\in
\sum_{\substack{\ell(\zeta)\le L-1\\ \Ht(\zeta)\le H-N}}
       \mathbb C X(\zeta)u.
\end{equation}
If $\gamma_x,\gamma'_x$ have no common entry and
$\gamma_y,\gamma'_y$ have no common entry, then
\begin{equation}\label{eq:pbw-product}
X(\gamma)X(\gamma')u\in\pm\,X(\gamma\bowtie\gamma')u+
\sum_{\substack{\ell(\zeta)\le L-1\\ \Ht(\zeta)\le H-N}}
       \mathbb C X(\zeta)u.
\end{equation}

\end{lemma}

\begin{proof}
We proceed by induction on the sum $L=\ell(\gamma)+\ell(\gamma')$ of the two lengths, allowing arbitrary words of length $L$ in the reordering argument. The cases $L=0,1$ are clear. To put a word in PBW order, we use
\[
 a(i)b(j)=(-1)^{|a||b|}b(j)a(i)+[a(i),b(j)].
\]
In particular, $a(i)^2=\tfrac12[a(i),a(i)]$ if $a$ is odd. Each nonzero bracket replaces two factors by a root or Cartan element of index $i+j$, or contributes a central term when $i+j=0$. Thus the length decreases by at least one and the true height decreases by $N$ or $2N$, respectively. When the resulting factors act on $u$, replacing $h(s)$ by $\varphi(h(s))$ for $0\le s\le N$ decreases the true height by $N-s$. Hence, by induction, every term involving a bracket has length at most $L-1$ and true height at most $H-N$.

If an odd factor occurs twice, reordering brings the two copies together, so every term involves a bracket. This gives \eqref{eq:pbw-product2}. Otherwise, the unique term obtained without a bracket is $\pm X(\gamma\bowtie\gamma')u$, which gives \eqref{eq:pbw-product}.
\end{proof}
\begin{proposition}
    \label{lem:singular-cyclicity}
Assume that  $\varphi(h(N))\ne0$. Let $w\in \Mhat$ be a nonzero singular vector. Then
$U(\ghat)w=\Mhat$ if and only if $w\in\C^\times u$.
\end{proposition}
\begin{proof}
If $w\in\C^\times u$, then clearly $U(\ghat)w=\Mhat$. Conversely, let $w\notin\C u$ be a nonzero singular vector, write it as in \eqref{eq:leading-expansion}, and suppose that $U(\ghat)w=\Mhat$.

We first show that $l>0$. If $l=0$, then $H=0$ and the coefficient of $u$ is nonzero. Every other PBW monomial of true height zero is a product of $y(N)$ and $f(N)$, which occurs only for $\varepsilon=0$, and has smaller weight. Since $w$ is a weight vector, this gives $w\in\C u$, a contradiction. Hence, by Lemma~\ref{lem:root-annihilator-symbol},
\[
 w=Pu+\sum_{\gamma\in J'(H,l)}c_\gamma X(\gamma)u,\qquad
 0\ne P=\sum_{\gamma\in\bar J(H,l)}c_\gamma h(\gamma_h)
 \in\C[h(-1),h(-2),\ldots],
\]
and $H\ge(N+1)l>0$.

Also $w$ has weight $\varphi(h(0))$, so $gw=\varphi(g)w$ for all $g\in S$. By the super-PBW theorem, $U(\ghat)w=\sum_{\gamma'\in\Gamma}\C X(\gamma')w$. Hence
\[
 u=\sum_{\gamma'}d_{\gamma'}X(\gamma')w
   =\sum_{\gamma',\gamma}d_{\gamma'}c_\gamma X(\gamma')X(\gamma)u
\]
for finitely many nonzero $d_{\gamma'}$. Define $H',l'$ as  follows:

\begin{align*}
H'&=\max\{\Ht(\gamma')\mid  \gamma'\in\Gamma,\  d_{\gamma'}\ne0\},\\
l'&=\min\{\textcolor{black}{\ell(\gamma')}\mid  \gamma'\in\Gamma,\ d_{\gamma'}\ne0,\ \textcolor{black}{\Ht(\gamma')}=H'\}.
\end{align*}
By Lemma~\ref{lem:pbw-product},
\textcolor{black}{a PBW term of true height $H+H'$ and length $l+l'$ can occur in a summand with $d_{\gamma'}c_\gamma\ne0$ only if}
$\gamma'\in \bar{J}(H',l')$ and $\gamma\in \bar{J}(H,l)$.
Indeed, since $h$ is even, we have
\textcolor{black}{the following congruences modulo $\Mhat'(H+H',l+l')$: }

\begin{equation}
\begin{aligned}
u&\equiv \sum_{\gamma'\in \bar{J}(H',l'),\ \textcolor{black}{\gamma}\in \bar{J}(H,l)}
d_{\gamma'}c_{\gamma}X(\gamma'\bowtie\textcolor{black}{\gamma})u\\
&\equiv \sum_{\gamma'\in \bar{J}(H',l')}
d_{\gamma'}e(\gamma'_e)x(\gamma_x')h(\gamma_h')Py(\gamma_y')f(\gamma_f')u\\
&\equiv \sum_{\textcolor{black}{(\gamma'_e,\gamma'_x,\gamma'_y,\gamma'_f)}}
e(\gamma'_e)x(\gamma_x')\left(\sum_{\textcolor{black}{\substack{\gamma'_h:\ \gamma'\in\bar J(H',l')\\ d_{\gamma'}\ne0}}}d_{\gamma'}h(\gamma_h')P\right)y(\gamma_y')f(\gamma_f')u,\label{inner}
\end{aligned}
\end{equation}
where the outer sum in the last line runs over the distinct root tuples $(\gamma'_e,\gamma'_x,\gamma'_y,\gamma'_f)$ occurring for $\gamma'\in\bar J(H',l')$ with $d_{\gamma'}\ne0$.

\textcolor{black}{At least one such root tuple occurs by the definition of $H'$ and $l'$. For a fixed root tuple, the distinct Cartan monomials $h(\gamma'_h)$ are linearly independent. Thus the inner sum in \eqref{inner} is nonzero, since $P\ne0$ and the polynomial ring is an integral domain. Terms from distinct root tuples have disjoint PBW supports.}
So $0=\Ht(u)\geq H'+H\geq H>0$, a contradiction.
Thus $w\in \C u$.
\end{proof}
\begin{remark}\label{rem:singular-cyclicity-degenerate}
The assumption $\varphi(h(N))\ne0$ in Proposition~\ref{lem:singular-cyclicity}
is essential. Take $\varepsilon=0$, $N=2$ and $\varphi(h(1))=\varphi(h(2))=0$.
The defining relations show that $y(1)y(2)u$ and $e(-1)y(1)y(2)u$ are
singular vectors, and
that $y(2)y(1)y(2)u=x(1)y(1)y(2)u=0$. Hence
\[
 \bigl(e(-1)y(1)y(2)\bigr)^2u
 =e(-1)y(1)\bigl(e(-1)y(2)+x(1)\bigr)y(1)y(2)u=0,
\]
so $w=(1+e(-1)y(1)y(2))u$ is singular and
$(1-e(-1)y(1)y(2))w=u$, although $w\notin\C u$ by the super-PBW theorem.
\end{remark}

{\color{black}
\begin{example}\label{ex:critical-level-reducibility}
Assume that $\varphi(K)=-\tfrac32$. By \eqref{com-for} and \eqref{eq:sugawara-operators}, the operators $T(n)$ commute with $U(\ghat)$ and with one another. Thus every vector in $\C[T(n)\mid n\in\Z]u$ is singular.

For $n\ge N$ we have $T(n)u\in\C u$. For $n<N$ the two Cartan terms with indices $m=n-N$ and $m=N$ in \eqref{eq:sugawara-operators} give
\[
 T(n)u\equiv h(n-N)h(N)u\pmod{\Mhat'(2N-n,1)}.
\]
Consequently, $\C[T(n)\mid n\in\Z]u=\C[T(N-i)\mid i>0]u$.
\end{example}
}

\begin{lemma}\label{lem:simplicity-singular-line}
The module $\Mhat$ is irreducible if and only if the space of singular vectors is $\C u$.
\end{lemma}
\begin{proof}
If $\Mhat$ is irreducible, then $\varphi(h(N))\ne0$ by
Lemma~\ref{lem:degenerate-reducibility}, and Proposition~\ref{lem:singular-cyclicity}
shows that every singular vector is a scalar multiple of $u$.

Conversely, suppose that the space of singular vectors is $\C u$. Let $W$ be a nonzero submodule. Choose a nonzero weight vector $w\in W$ of minimal true height $H=\Ht(w)$ and, among such vectors, of maximal weight $\lambda$. This is possible since each PBW monomial of true height $H$ contains at most $H$ factors from $e,x$, so its weight differs from $\varphi(h(0))$ by an integer at most $2H$.

Write $w=\sum_{\gamma\in\Gamma}c_\gamma X(\gamma)u$ with only finitely many
nonzero $c_\gamma\in\C$. Let $a(j)$ be one of
$x(\varepsilon-1+i)$, $e(\varepsilon-1+i)$, $h(i)$, $y(N-\varepsilon+i)$,
$f(N-\varepsilon+i)$, where $i\in\Z_{>0}$. Then
\[
 (a(j)-\varphi(a(j)))w
   =\sum_{\gamma\in\Gamma}c_\gamma[a(j),X(\gamma)]u.
\]
For $j>0$, if the left-hand side is nonzero, Lemma~\ref{lem:height-accounting} gives
\[
 \Ht((a(j)-\varphi(a(j)))w)\le H-j<H,
\]
contrary to the minimality of $H$. Thus $(a(j)-\varphi(a(j)))w=0$.

If $\varepsilon=0$, it remains to consider $a(0)w$ for $a=x,e$. If $a(0)w\ne0$, then $\Ht(a(0)w)\le H$, so equality holds by minimality. Its weight is strictly greater than $\lambda$, a contradiction. Hence $x(0)w=e(0)w=0$.
Thus $w$ is a singular vector and hence $w\in\C u$. Since $w\ne0$,
we have $W=\Mhat$, as desired.
\end{proof}

The proof also gives the following corollary.
\begin{corollary}
    Any nonzero \(\ghat\)-submodule of $\Mhat$ has a nonzero  singular vector.
\end{corollary}

\begin{lemma}\label{lem:root-pair-coefficients}
Assume $\varphi(h(N))\ne0$, and let $w\notin\C u$ be a singular vector,
written as in \eqref{eq:leading-expansion}. Suppose $c_{\gamma}\neq 0$ for some  \(\gamma\in \bar J(H,l)\) with $\gamma_{a}=\emptytuple$ for $a\in\{e,x,f,y\}$ and $\gamma_{h}=(m_1, \ldots, m_{l})\in \Gamma_{-1}^{\bar0}$.
Fix any $1\leq k\leq l$ and set $\bar{\gamma}_{h}=(m_1, \ldots, \widehat{m_k}, \ldots, m_{l})$.
For $1\le i\le-m_k$, define $\gamma^{(i)}_{\bar0},\ \gamma^{(i)}_{\bar1}\in\Gamma$ by
\[X(\gamma^{(i)}_{\bar0})=e(\varepsilon-i)h(\bar\gamma_h)f(N+m_k-\varepsilon+i),\qquad
 X(\gamma^{(i)}_{\bar1})=x(\varepsilon-i)h(\bar\gamma_h)y(N+m_k-\varepsilon+i).
\]
Then we have
\(c_{\gamma^{(i)}_{\bar0}}=\frac{2 c_\gamma}{\varphi(h(N))}\bigl|\{1\le j\le l\mid m_j=m_k\}\bigr|
,\
 c_{\gamma^{(i)}_{\bar1}}=\frac{- c_\gamma}{\varphi(h(N))}|\{1 \le j\leq l\mid m_j=m_k\}|
\).
\end{lemma}
\begin{proof}
Similarly as in the proof of Proposition~\ref{lem:singular-cyclicity}, we show $l>0$.

Set ${\color{black}\widetilde{\gamma}_{\bar 0}}\in \Gamma$ with $({\color{black}\widetilde{\gamma}_{\bar 0}})_{h}=\bar{\gamma}_{h},({\color{black}\widetilde{\gamma}_{\bar 0}})_{f}=(N+m_k-\varepsilon+i), ({\color{black}\widetilde{\gamma}_{\bar 0}})_{a}=\emptytuple \ \text{for} \ a=x,y,e$, and  set ${\color{black}\widetilde{\gamma}_{\bar 1}}\in \Gamma$ with $({\color{black}\widetilde{\gamma}_{\bar 1}})_{h}=\bar{\gamma}_{h},({\color{black}\widetilde{\gamma}_{\bar 1}})_{y}=(N+m_k-\varepsilon+i), ({\color{black}\widetilde{\gamma}_{\bar 1}})_{b}=\emptytuple \ \text{for} \ b=x,f,e$.
Note that $\Ht({\color{black}\widetilde{\gamma}_{\bar 0}})=\Ht(\bar{\gamma}_h)-m_{k}+\varepsilon-i=
H-N+\varepsilon-i=\Ht({\color{black}\widetilde{\gamma}_{\bar 1}})
$ and $\ell({\color{black}\widetilde{\gamma}_{\bar 0}})=\ell({\color{black}\widetilde{\gamma}_{\bar 1}})=l$.

Fix any integer $1 \leq i\leq -m_{k}$. Applying $f(N-\varepsilon+i)$ to $w$, we have
\begin{equation*}
\begin{aligned}
 0=f(N-\varepsilon+i)w&=\sum_{\gamma'\in J(H,l)}c_{\gamma'}f(N-\varepsilon+i)X(\gamma')u\\
&=\sum_{\gamma'\in J(H,l)}c_{\gamma'}[f(N-\varepsilon+i),X(\gamma')]u.
\end{aligned}
\end{equation*}
Write each commutator in the  form of \eqref{eq:pbw-three-sums}.

If $\gamma'_1\in I_{1}(\gamma', N-\varepsilon+i)$, let $p=\ell(\gamma')-\ell(\gamma'_1)\in\Z_{\geq 0}$. Then we have
\begin{align*}
\Ht(\gamma'_1)&=\Ht(\gamma')-N+\varepsilon-i-Np\\
   &\leq H-N+\varepsilon-i-Np\leq \Ht({\color{black}\widetilde{\gamma}_{\bar 0}}).
\end{align*}
Thus $\Ht(\gamma'_1)=\Ht({\color{black}\widetilde{\gamma}_{\bar 0}})$ if and only if $\Ht(\gamma')=H$ and $p=0$. If $\gamma'_1={\color{black}\widetilde{\gamma}_{\bar 0}}$, then  $\Ht(\gamma')=H$ and $\ell(\gamma')=\ell(\gamma'_1)=\ell({\color{black}\widetilde{\gamma}_{\bar 0}})=l$.  This implies that $\gamma'\in \bar J(H,l)$.
By Lemma 3.3, we see that $\gamma'_{x}=\gamma'_{e}=\gamma'_{f}=\gamma'_{y}=\emptytuple$ and $\gamma'_{h}=(m_1',\ldots,m_l' )\in \Gamma^{\bar{0}}_{-1}$.
Then $[f(N-\varepsilon+i), X(\gamma')]$ gives rise to $\gamma_1'={\color{black}\widetilde{\gamma}_{\bar 0}}$ only if  $m_j'=m_k$ for some $1 \leq j\leq l$ and $(m_1',\ldots,\widehat{m_j'},\ldots, m_l' )=(m_1,\ldots,\widehat{m_k},\ldots, m_l )=\bar{\gamma}_h
$, forcing $\gamma'=\gamma$.

If $\gamma'_2\in I_{2}(\gamma', N-\varepsilon+i,n)$ for some $0 \leq n\leq N$, let $p=\ell(\gamma')-\ell(\gamma'_2)\in\Z_{> 0}$. Then we have
\begin{align*}
   \Ht(\gamma'_2)&=\Ht(\gamma')-N+\varepsilon-i-Np+n\\
   &\leq H-N+\varepsilon-i-Np+n\leq \Ht({\color{black}\widetilde{\gamma}_{\bar 0}}).
\end{align*}
Thus $\Ht(\gamma'_2)=\Ht({\color{black}\widetilde{\gamma}_{\bar 0}})$ if and only if $\Ht(\gamma')=H$ and $p=1, n=N$.
If $\gamma'_2={\color{black}\widetilde{\gamma}_{\bar 0}}$, then $\ell(\gamma')=\ell(\gamma'_2)+1=\ell({\color{black}\widetilde{\gamma}_{\bar 0}})+1=l+1$.
Write $\gamma'=(\gamma_e',\gamma_x',\gamma_h',\gamma_y',\gamma_f')\in \Gamma$.
{\color{black}
Since $p=1$ and $n=N$, evaluating $h(N)u$ accounts for the entire drop in length.
Thus an $I_2$ contribution to $X({\color{black}\widetilde{\gamma}_{\bar 0}})u$ must come directly from
\mbox{$[f(N-\varepsilon+i),e(\varepsilon-i)]=-h(N)$}, which forces
$\gamma'=\gamma^{(i)}_{\bar0}$.}

If $\gamma'_3\in I_{3}(\gamma', N-\varepsilon+i)$, let $p=\ell(\gamma')-\ell(\gamma'_3)\in\Z_{> 0}$. Then we have
\begin{align*}
\Ht(\gamma'_3)&=\Ht(\gamma')-N+\varepsilon-i-Np\\
   &\leq H-N+\varepsilon-i-Np<H-N+\varepsilon-i=\Ht({\color{black}\widetilde{\gamma}_{\bar 0}}).
\end{align*}
Hence the terms of $\gamma_3'$ make no contribution to $X({\color{black}\widetilde{\gamma}_{\bar 0}})u$.

From the above arguments we can deduce that
\begin{align*}
 & \quad f(N-\varepsilon+i)w\equiv  c_{\gamma}[f(N-\varepsilon+i), X(\gamma)]u+
 c_{\gamma^{(i)}_{\bar0}}[f(N-\varepsilon+i), X(\gamma^{(i)}_{\bar0})]u
 \\
&
\equiv  c_{\gamma}\sum_{m_j=m_k}h(m_1)\cdots h(m_{j-1})
[f(N-\varepsilon+i), h(m_j)]
h(m_{j+1})\cdots h(m_{l})
u\\
&\quad +c_{\gamma^{(i)}_{\bar0}}[f(N-\varepsilon+i), e(\varepsilon-i)]h(m_1)\cdots
\widehat{h(m_k)}\cdots h(m_l)f(N+m_k-\varepsilon+i)u\displaybreak[1]\\
&\equiv 2c_{\gamma}\sum_{m_j=m_k}h(m_1)\cdots h(m_{j-1})\cdots
\widehat{h(m_j)}\cdots h(m_{l})f(N+m_k-\varepsilon+i)
u\\
&\quad +c_{\gamma^{(i)}_{\bar0}}[f(N-\varepsilon+i), e(\varepsilon-i)]
X({\color{black}\widetilde{\gamma}_{\bar 0}})u\\
&\equiv 2c_{\gamma}|\{
1 \leq j\leq l \mid m_j=m_k\}|
X({\color{black}\widetilde{\gamma}_{\bar 0}})u-c_{\gamma^{(i)}_{\bar0}}
X({\color{black}\widetilde{\gamma}_{\bar 0}})h(N)u\\
&\equiv \bigl(2c_{\gamma}|\{
1 \leq j\leq l \mid m_j=m_k\}| -c_{\gamma^{(i)}_{\bar0}}\varphi(h(N))\bigr)X({\color{black}\widetilde{\gamma}_{\bar 0}})u
 \qquad \text{mod} \quad \sum_{\eta\in\Gamma\setminus\{{\color{black}\widetilde{\gamma}_{\bar 0}}\}}\C X(\eta)u.
\end{align*}
Since $w$ is a singular vector, we have $f(N-\varepsilon+i)w=0$.
The first equation follows.

The second is proved similarly, and we omit the details.
\end{proof}
\subsection{Irreducibility in the noncritical case}

Now we consider the case  $\varphi(K)\neq -\frac{3}{2}$. Use the same notation as in  Subsection~\ref{subsec:standard-singular} and assume
that $\varphi(h(N))\neq 0$.

\begin{lemma}\label{lem:noncritical-obstruction}
If $\varphi(K)\neq -\frac{3}{2}$, then  the space of singular vectors
in $\Mhat=\Mhat(\varphi)$ is $\C u$.
\end{lemma}
\begin{proof}
Assume that $\Mhat$ has a nonzero singular vector  $w\notin\C u$. Write $w$ as in \eqref{eq:leading-expansion}. Then there exist $H,l\in \Z_{>0}$ such that $w\in \Mhat(H,l)$ and $c_{\gamma}\neq  0$ for some $\gamma\in \bar J(H,l)$. By
Lemma~\ref{lem:root-annihilator-symbol}, we have that
$X(\gamma)=h(\gamma_h)$ with
$\gamma_h=(m_1,\ldots,m_l)\in \Gamma_{-1}^{\bar0}$.
Fix any $1\leq k\leq l$. Define $\bar\gamma_h=(m_1,\ldots,\widehat{m_k}, \ldots, m_{l})$ and $\bar{\gamma}=(\emptytuple, \emptytuple, \bar{\gamma}_{h}, \emptytuple, \emptytuple)\in \Gamma$. It is clear that $\Ht(\bar{\gamma})=H-N+m_{k}$ and $\ell(\bar{\gamma})=l-1$.

 For any integer $1 \leq i\leq -m_{k}$, define
 $\gamma^{(i)}_{\bar0}$ and $\gamma^{(i)}_{\bar1}$   by
 \begin{align*}
X(\gamma^{(i)}_{\bar0})=e(\varepsilon-i)h(m_1)\ldots \widehat{h(m_k)} \ldots h(m_l)f(N+m_k-\varepsilon+i),\\
X(\gamma^{(i)}_{\bar1})=x(\varepsilon-i)h(m_1)\ldots \widehat{h(m_k)} \ldots h(m_l)y(N+m_k-\varepsilon+i).
\end{align*}
Then $c_{\gamma^{(i)}_{\bar0}}=\frac{2c_{\gamma}}{\varphi(h(N))}|\{1\leq  j\leq l\mid m_j=m_k
\}|\neq 0$ and $c_{\gamma^{(i)}_{\bar1}}=-\frac{c_{\gamma}}{\varphi(h(N))}|\{1\leq  j\leq l\mid m_j=m_k
\}|\neq 0$ for all $1 \leq i\leq -m_{k}$ by Lemma~\ref{lem:root-pair-coefficients}.
Applying $h(-m_{k})-\varphi(h(-m_{k}))$ to $w$, we can get
\begin{equation*}
\begin{aligned}
 (h(-m_{k})-\varphi(h(-m_{k})))w&=\sum_{\gamma'\in J(H,l)}c_{\gamma'}(h(-m_{k})-\varphi(h(-m_{k})))X(\gamma')u\\
&=\sum_{\gamma'\in J(H,l)}c_{\gamma'}[h(-m_{k}),X(\gamma')]u.
\end{aligned}
\end{equation*}
Write each commutator in the form of
\eqref{eq:pbw-three-sums}.

Suppose $\gamma'\in J'(H,l)$. Then $\Ht(\gamma')<H$ or $\Ht(\gamma')=H, \ \ell(\gamma')>l$.
Consider a PBW term $X(\gamma'_1)u$ from $I_1(\gamma',-m_k)$ or
$I_3(\gamma',-m_k)$, and set $p=\ell(\gamma')-\ell(\gamma'_1)\in \Z_{\geq 0}$. {\color{black}If $\gamma'_1=\bar\gamma$, then $p=0$ is impossible.}
For $p\ge1$, we have
\begin{align*}
\Ht(\gamma'_1)&=\Ht(\gamma')+m_k-Np\\
 &\le H+m_k-Np\le H+m_k-N=\Ht(\bar\gamma).
\end{align*}
Equality holds if and only if $\Ht(\gamma')=H$ and $p=1$.
If $\gamma'_1=\bar{\gamma}$,
then  $\Ht(\gamma')=H$ and $\ell(\gamma')=\ell(\gamma'_1)+1=\ell(\bar{\gamma})+1=l$.
 This implies that $\gamma'\in \bar J(H,l)$,
contradicting $\gamma'\in J'(H,l)$.

Consider a term $X(\gamma'_2)h(n)u$ from
$\gamma'_2\in I_2(\gamma',-m_k,n)$ with $0\le n\le N$. Set
$p=\ell(\gamma')-\ell(\gamma'_2)\in
\Z_{>0}$.
{\color{black}All Cartan factors of $X(\gamma')$ have negative indices.
The first bracket with $h(-m_k)$ gives a root vector or a multiple of $K$.
Thus producing $h(n)$ requires a further bracket, which reduces the length by one.
The factor $h(n)$ itself does not count towards $\ell(\gamma'_2)$.}
Hence $p\ge2$, and
\begin{align*}
\Ht(\gamma'_2)&=\Ht(\gamma')+m_k-Np+n\\
 &\le H+m_k-Np+N\le H+m_k-N=\Ht(\bar\gamma).
\end{align*}
If $\gamma'_2=\bar\gamma$, equality forces $\Ht(\gamma')=H$, $p=2$, and
$n=N$. In particular, $\ell(\gamma')=\ell(\bar\gamma)+2=l+1$.
{\color{black}Since $p=2$, exactly two brackets occur. To produce $h(N)$ they must involve
two opposite root factors, leaving the factors of $h(\bar\gamma_h)$ unchanged.
Write $\varepsilon-i$ and $j$ for the indices of the positive and negative root factors,
respectively. The PBW bounds give $i\ge1$ and $j\le N-\varepsilon$, while
$-m_k+\varepsilon-i+j=N$ gives $j=N+m_k-\varepsilon+i$ and hence $i\le-m_k$.}
{\color{black}Thus} $[h(-m_k), X(\gamma')]u$ gives rise to $X(\bar{\gamma})h(N)u$ if and only if
$\gamma'=\gamma^{(i)}_{\bar0}$ or $\gamma'=\gamma^{(i)}_{\bar1}$ for some $1\le i\le-m_k$.

Suppose $\gamma'\in\bar J(H,l)$ with $c_{\gamma'}\ne0$. Then $\gamma'=(\emptytuple, \emptytuple,\gamma'_h, \emptytuple,\emptytuple)\in\Gamma$ with $\gamma_h'=(m_1',\ldots, m_{l}')\in \Gamma_{-1}^{\bar0}$, by Lemma~\ref{lem:root-annihilator-symbol}. Hence only $\gamma'=\gamma$ can contribute to the coefficient of
$X(\bar\gamma)u$. In this case,
we have
\begin{equation}\label{eq:bar-gamma}
    [h(-m_k), X(\gamma)]u=-2m_k\varphi(K)|\{1 \leq j\leq l
    \mid m_j=m_k\}|X(\bar\gamma)u.
\end{equation}

From the above arguments, we can deduce, modulo the space $\sum_{\eta\in \Gamma\backslash\{\bar{\gamma}\}}\C X(\eta)u$,
the equivalence:
\begin{align*}
 & \quad (h(-m_k)-\varphi(h(-m_k)))w\equiv  c_{\gamma}[h(-m_k), X(\gamma)]u+\sum_{s=0,1}\sum_{i=1}^{-m_k}
 c_{\gamma^{(i)}_{\bar s}}[h(-m_k), X(\gamma^{(i)}_{\bar s})]u
\end{align*}
and, by straightforward calculation, the equivalences:
\begin{align*}
&\quad[h(-m_k), e(\varepsilon-i)h(\bar\gamma_h)f(N+m_k-\varepsilon+i)]u
\equiv
2\varphi(h(N))X(\bar{\gamma})u,\\
&\quad[h(-m_k), x(\varepsilon-i)h(\bar\gamma_h)y(N+m_k-\varepsilon+i)]u
\equiv
\varphi(h(N))X(\bar{\gamma})u  \quad
\end{align*}
Combining the above formula with \eqref{eq:bar-gamma},  we obtain that the coefficient of $X(\bar\gamma)u$ in \((h(-m_k)-\varphi(h(-m_k)))w\) equals
\[
-c_{\gamma}m_k(2\varphi(K)+3)
|\{1\leq j\leq l\mid m_j=m_k\}|,\]
which is nonzero by our assumptions, contradicting the fact that $w$ is a singular vector. So we must have $w\in \C u$, as desired.
\end{proof}

\begin{theorem}\label{thm:standard-simplicity}
The $\widehat{\mathfrak{osp}}(1,2)$-module $\Mhat$ is irreducible if and only if
\(
\varphi(h(N))\ne0\ \text{and}\ \varphi(K)\ne-\frac32.
\)
\end{theorem}
\begin{proof}
The sufficiency follows from Lemmas~\ref{lem:simplicity-singular-line} and~\ref{lem:noncritical-obstruction}.
The necessity follows from Lemma ~\ref{lem:degenerate-reducibility} and
Example~\ref{ex:critical-level-reducibility}.
\end{proof}
By the isomorphisms in ~\eqref{eq:spectral-reduction} and ~\eqref{eq:normalized-affine-reduction}, we can obtain the first main result.

\begin{theorem}\label{thm:general-simplicity}
Let $(N_1,N_2,r)$ be admissible and set $N=N_1+N_2+1$.
Let $\varphi:S_{(N_1,N_2,r)}\to\C_{\bar0}$ be an even Lie superalgebra homomorphism.
Then the $\ghat$-module $\Mhat(\varphi_{N_1,N_2,r})$ is irreducible if and only if
$\varphi(h(N))\ne0$ and $\varphi(K)\ne-\frac32$.
\end{theorem}

\textcolor{black}{As an application, we obtain the following
irreducibility criterion for the modules $W_N^{(r)}(\psi)$ over the Takiff
superalgebra $\mathcal T_N(\g)$.}

\begin{corollary}\label{cor:takiff-simplicity}
\label{prop:osp-takiff-simplicity}\label{thm:general-takiff-simplicity}
Let $N\ge1$ and $r=q+\varepsilon/2$, where $q\in\Z_{\ge0}$,
$\varepsilon\in\{0,1\}$ and $2q+\varepsilon\le N+1$.
Write $\lambda_N=\psi(\overline{h(N)})$. The Takiff module $W_N^{(r)}(\psi)$ is irreducible if and only if
$\lambda_N\ne0$. In particular, the same criterion holds for
$V(\psi)=W_N^{(0)}(\psi)$.
\end{corollary}
\begin{proof}
{\color{black}
If $\lambda_N=0$, then $W_N^{(r)}(\psi)$ is reducible by
Lemma~\ref{lem:osp-takiff-degenerate}. Suppose that $\lambda_N\ne0$, and
regard $W_N^{(r)}(\psi)$ as a $\ghat_{\ge0}$-module with $K$ acting trivially.
By \eqref{eq:osp-takiff-induction} and Theorem~\ref{thm:general-simplicity},
the induced $\ghat$-module is irreducible, since $\varphi(K)=0$ and
$\varphi(h(N))=\lambda_N\ne0$. By the super-PBW theorem, $U(\ghat)$ is free
as a right $U(\ghat_{\ge0})$-module. Thus any nonzero proper submodule of
$W_N^{(r)}(\psi)$ would induce a nonzero proper submodule of the induced
module. Hence $W_N^{(r)}(\psi)$ is irreducible.\par}
\end{proof}

\subsection{Irreducibility in the critical case}\label{subsec:critical-structure}\label{subsec:critical}
Throughout this subsection, we use the standard triple
$(\varepsilon-1,N-\varepsilon,\varepsilon/2)$ from Section~\ref{subsec:standard-singular} and assume that
$\varphi(h(N))\neq 0$ unless otherwise stated.

{\color{black}
We first consider the operators $T(n)$, $n\in\Z$. Noting that
\(
 x(j-N+\varepsilon-1)u=e(j-N+\varepsilon-1)u=y(j-\varepsilon)u=f(j-\varepsilon)u=h(j)u=0
\) for all $j>N$, we have the following equalities for any $n<N$:

\[
\begin{aligned}
 2T(n)u
 &={}\sum_{i>0}\Bigl(-x(-i)y(n+i)+y(-i)x(n+i)\\
 &\qquad\qquad +2e(-i)f(n+i)+2f(-i)e(n+i)+h(-i)h(n+i)\Bigr)u\\
 &\quad+\sum_{i\le0}\Bigl(y(n+i)x(-i)-x(n+i)y(-i)\\
 &\qquad\qquad +2f(n+i)e(-i)+2e(n+i)f(-i)+h(n+i)h(-i)\Bigr)u=\tau(n)u,
\end{aligned}
\]
where
\begin{equation}\label{eq:sugawara-full-pbw}
\begin{aligned}
 \tau(n)={}&\sum_{i=1}^{N-n}\bigl(-2x(\varepsilon-i)y(n-\varepsilon+i)
+4e(\varepsilon-i)f(n-\varepsilon+i)\bigr)\\
&+2\sum_{i=n+1}^{N}h(n-i)h(i)
    +\sum_{i=0}^{n}h(n-i)h(i)+(n+1-2\varepsilon)h(n),\quad \text{if}\ 0\leq n<N,\\
 \tau(n)={}&\sum_{i=1}^{N-n}\bigl(-2x(\varepsilon-i)y(n-\varepsilon+i)
    +4e(\varepsilon-i)f(n-\varepsilon+i)\bigr)\\
&+\sum_{n<i<0}h(i)h(n-i)
+2\sum_{i=0}^{N}h(n-i)h(i)+(n+1-2\varepsilon)h(n),\quad \text{if}\ n<0.
\end{aligned}
\end{equation}
\par}

For convenience, we denote
\[
T'(n)=\frac{T(n)}{\varphi(h(N))},\ \text{and}\ \tau'(n)=\frac{\tau(n)}{2\varphi(h(N))}.\]
Hence we have \(
 T'(n)u=\tau'(n)u\equiv h(n-N)u\pmod{\Mhat'(2N-n,1)}\) for any $n<N$.
Moreover,
for  $n_1,n_2<N$ we have
\begin{equation*}
 T'(n_1)T'(n_2)u
=T'(n_1)\tau'(n_2)u=\tau'(n_2)T'(n_1)u=\tau'(n_2)\tau'(n_1)u.
\end{equation*}
Then for any polynomial $P$ in $k$ variables, we have $P(T'(n_1),\ldots,T'(n_k))u=P(\tau'(n_1),\ldots,\tau'(n_k))u$.

We define a total order on $\Z_{\geq 0}\times \Z_{\geq 0}$ as follows:
for any $(H,l),~(H',l')\in \Z_{\geq 0}\times \Z_{\geq 0}$,
write $(H',l')\prec(H,l)$ if $H'<H$, or $H'=H$ and $l'>l$.
\begin{lemma}\label{lem:critical-singular-polynomials}
Suppose that $\varphi(K)=-\frac{3}{2}$.
The space of singular vectors in $\Mhat$ is $\C[T(N-i), i>0]u$.
\end{lemma}
\begin{proof}
It is clear that all vectors in $\C[T(N-i), i>0]u$ are singular vectors in $\Mhat$.

Conversely, let $w\notin\C u$ be a singular vector and choose $H,l$ such that $w\in\Mhat(H,l)\setminus\Mhat'(H,l)$. By Lemma~\ref{lem:root-annihilator-symbol},
\[
 w\equiv P(h(-1),\ldots,h(-m))u\pmod{\Mhat'(H,l)},
\]
where $P$ is a polynomial in $h(-1),\ldots,h(-m)$ for some $m>0$ and each of its monomials has true height $H$ and length $l$. In particular, $H\ge(N+1)l$.

We proceed by induction on $(H,l)$ with respect to $\prec$. For fixed $H$, the above bound leaves only finitely many possible values of $l$. Since
\[
 T'(N-i)u=\tau'(N-i)u\equiv h(-i)u\pmod{\Mhat'(N+i,1)}\quad(i>0),
\]
applying Lemma~\ref{lem:pbw-product} to the corresponding products of the $\tau'(N-i)$ gives
\[
 P(T'(N-1),\ldots,T'(N-m))u-w\in\Mhat'(H,l).
\]
This is a singular vector and hence belongs to $\C[T(N-i)\mid i>0]u$ by induction. Consequently, $w\in\C[T(N-i)\mid i>0]u$, as desired.
\end{proof}

Let \(\Gamma^{(0)}=\{\gamma\in\Gamma\mid\gamma_h=\emptytuple\}\).
For \(\gamma\in\Gamma\), write
\(\gamma^{(0)}=(\gamma_e,\gamma_x,\emptytuple,\gamma_y,\gamma_f)\in\Gamma^{(0)}\).
Then $\Mhat$ is free over the polynomial algebra
$\C[T(N-i)\mid i>0]$ with basis $\{X(\gamma)u\mid\gamma\in\Gamma^{(0)}\}$.

\begin{lemma}\label{lem:critical-coefficient-basis}
Let \(\gamma\in\Gamma\) with \(\gamma_h=(m_1,\ldots,m_s)\), \(s>0\),
and write \(H=\Ht(\gamma)\) and \(l=\ell(\gamma)\). Then
\[
 X(\gamma)u
 =X(\gamma^{(0)})\prod_{j=1}^{s}
    \bigl(h(m_j)-\tau'(N+m_j)\bigr)u+w',\]
    for some $
w'\in\sum_{\substack{\gamma'\in\Gamma^{(0)}\\\Ht(\gamma')<H}}
X(\gamma')\C[T(N-i)\mid i>0] u.$ Moreover,
\[
 X(\gamma)u\in
 \sum_{\substack{\gamma'\in\Gamma^{(0)}\\
    (\Ht(\gamma'),\ell(\gamma'))\prec(H,l+s-1)}}
 X(\gamma')\C[T(N-i)\mid i>0] u.
\]
\end{lemma}

\begin{proof}

We prove the first statement by induction on $H$.
As before, set $\bar{\gamma_h}=(m_1,\ldots, m_{s-1})$ and $\bar{\gamma}=(\gamma_e,\gamma_x,\bar{\gamma}_h, \gamma_y,\gamma_f)$.
For $n\ge0$, set
\[
\Mhat_{<n}=\sum_{\substack{\eta\in\Gamma^{(0)}\\\Ht(\eta)<n}}
         X(\eta)\C[T(N-i)\mid i>0]u.
\]
Note that
\begin{align*}
    X(\gamma)u&\equiv X(\gamma^{(0)})h(m_1)h(m_2)\cdots h(m_s)u\\
    &\equiv X(\gamma^{(0)})T'(N+m_1)\cdots T'(N+m_s)u \mod{\Mhat'(H,l)}.
\end{align*}
By induction on $(\Ht(\eta), \ell(\eta))$, we can show that
$X(\eta)u\in \Mhat_{<n}$ for all  $\eta\in \Gamma, \Ht(\eta)<n$.
Since $\Ht{\bar{\gamma}}=H-N+m_s$,  we have $h(m_s) \Mhat_{<H-N+m_s}\subseteq \Mhat_{<H}$. Using the induction hypothesis repeatedly, we obtain
\begin{align*}
    X(\gamma)u&\equiv h(m_s)X(\bar{\gamma})u\\
    &\equiv h(m_s)X(\gamma^{(0)})\prod_{j=1}^{s-1}(h(m_j)-\tau'(N+m_j))u\\
    &\equiv X(\gamma^{(0)})\prod_{j=1}^{s-1}(h(m_j)-\tau'(N+m_j))h(m_s)u\\
    &\equiv X(\gamma^{(0)})\prod_{j=1}^{s}(h(m_j)-\tau'(N+m_j))u \mod{ \Mhat_{<H}}
\end{align*}
The result follows by induction on $H$.

Now for
 the second assertion, we note that
 \[
 X(\gamma^{(0)})(h(m_1)-\tau'(N+m_1))\cdots(h(m_s)-\tau'(N+m_s))u\in \Mhat'(H,l+s-1),
 \]
 by \eqref{eq:sugawara-full-pbw} and Lemma~\ref{lem:pbw-product}. Then the statement follows by the induction on $(H,l)$.
\end{proof}

{\color{black}
For $\varphi=\varphi_{\varepsilon-1,N-\varepsilon,\varepsilon/2}$ and $\btheta=(\theta_i)_{i>0}\in\C^{\Z_{>0}}$, define
\[
 \mathfrak m_{\btheta}=(T(N-i)-\theta_i\mid i>0),
 \qquad \textcolor{black}{M(\varphi;\btheta)}=\Mhat/U(\ghat)\mathfrak m_{\btheta}u.
\]
For any ideal $I$ of $\C[T(N-i)\mid i>0]$, set $M_I=\Mhat/U(\ghat)Iu$ and let $\bar u$ be the image of $u$. Since all $T(N-i), i>0$, are central at the critical level, $U(\ghat)Iu=I\Mhat$. As noted before Lemma~\ref{lem:critical-coefficient-basis}, $\Mhat$ is free over $\C[T(N-i)\mid i>0]$ with basis $\{X(\gamma)u\mid\gamma\in\Gamma^{(0)}\}$. Reducing this basis modulo $I$, we see that $M_I$ is free over $\C[T(N-i)\mid i>0]/I$ with basis $\{X(\gamma)\bar u\mid\gamma\in\Gamma^{(0)}\}$. Thus every $v\in M_I$ has a unique finite expansion
\[
 v=\sum_{\gamma\in\Gamma^{(0)}}P_{\gamma} X(\gamma)\bar u,
 \qquad P_{\gamma}\in\C[T(N-i)\mid i>0]/I.
\]
A vector $w\in M_I$ is a singular vector of weight $\lambda\in\C$ if $h(0)w=\lambda w$ and, for every $i\in\Z_{>0}$,
\[
\begin{aligned}
 x(\varepsilon-1+i)w&=e(\varepsilon-1+i)w=0,\\
 y(N-\varepsilon+i)w&=f(N-\varepsilon+i)w=(h(i)-\varphi(h(i)))w=0.
\end{aligned}
\]
For $H,l\in\Z_{\ge0}$, set
\[
\begin{aligned}
 M_I(H,l)&=\sum_{\gamma\in\Gamma^{(0)}\cap J(H,l)}
   \bigl(\C[T(N-i)\mid i>0]/I\bigr) X(\gamma)\bar u,\\
 M_I'(H,l)&=\sum_{\gamma\in\Gamma^{(0)}\cap J'(H,l)}
   \bigl(\C[T(N-i)\mid i>0]/I\bigr) X(\gamma)\bar u.
\end{aligned}
\]
\par}

\begin{lemma}\label{lem:critical-root-descent}
Let \(I\) be an ideal of \(\C[T(N-i)\mid i>0]\).
\begin{enumerate}[label=(\arabic*)]
\item \textcolor{black}{If $w\in M_I(H,l)\setminus M_I'(H,l)$ with $H>0$, then there is a root vector $a(m)\in S$ with $0<m\le H$ such that}
\begin{equation}\label{eq:critical-extraction}
 \textcolor{black}{a(m)w\in M_I(H-m,l-1)\setminus M_I'(H-m,l-1).}
\end{equation}
\item Every nonzero submodule of $M_I$ intersects
$\C[T(N-i)\mid i>0]\bar u$ nontrivially.
\item The space of singular vectors in $M_I$ is $\C[T(N-i)\mid i>0]\bar u$.
\end{enumerate}
\end{lemma}
\begin{proof}
\textcolor{black}{(1) Write $w=\sum_{\eta\in\Gamma^{(0)}}P_{\eta} X(\eta)\bar u$, where $P_{\eta}\in\C[T(N-i)\mid i>0]/I$. Choose $\gamma\in\Gamma^{(0)}\cap\bar J(H,l)$ with $P_{\gamma}\neq0$. Since $H>0$, we have $l\ge1$.}
So $\gamma_a\neq \emptytuple$ for some $a\in \{e,x,y,f\}$.

Choose a root factor $a(j)$ of $X(\gamma)$ with $j<N$, let $k$
be its multiplicity, and let $\gamma^-$ be obtained from $\gamma$ by reducing the multiplicity
of $a(j)$ by $1$. Note that $\Ht(\gamma^{-})=H-N+j, \ell(\gamma^{-})=l-1$.
\textcolor{black}{We have $0<N-j\le H$.
Choose $b\in\{e,x,y,f\}$ such that
$[b(N-j),a(j)]=\pm h(N)$. Then the root vector $b(N-j)$ belongs to $S$ and $b(N-j)\bar u=0$, by the definition of $S$.}

Since each $P_{\eta}$ acts centrally on $M_I$,
\[
 \textcolor{black}{b(N-j)w=\sum_{\eta\in\Gamma^{(0)}}
       P_{\eta}[b(N-j),X(\eta)]\bar u.}
\]
\textcolor{black}{For each $\eta$ with $P_{\eta}\ne0$, \eqref{eq:pbw-three-sums} gives}
\begin{equation}\label{eq:critical-root-reexpansion}
\begin{aligned}
 \textcolor{black}{[b(N-j),X(\eta)]\bar u}\in{}&
 \sum_{\eta'\in I_1(\eta,N-j)}\C X(\eta')\textcolor{black}{\bar u}\\
 &+\textcolor{black}{\sum_{n=0}^N\sum_{\eta''\in I_2(\eta,N-j,n)}}
       \C X(\eta'')h(\textcolor{black}{n})\textcolor{black}{\bar u}\\
 &+\sum_{\eta'''\in I_3(\eta,N-j)}\C X(\eta''')K\textcolor{black}{\bar u}.
\end{aligned}
\end{equation}

\textcolor{black}{We use \eqref{eq:height-accounting} to estimate the three sums in \eqref{eq:critical-root-reexpansion}.}
For $\eta'\in I_1(\eta,N-j)$ with $\ell(\eta)-\ell(\eta')\geq0$, we have
\[
 \Ht(\eta')=\Ht(\eta)-N+j
       -N\bigl(\ell(\eta)-\ell(\eta')\bigr)\le H-N+j=\Ht(\gamma^-).
\]
Equality forces $\Ht(\eta)=H$ and
$\ell(\eta')=\ell(\eta)\ge l>\ell(\gamma^-)$.
Thus no term in this sum contributes to the coefficient at $X(\gamma^-)\bar u$.

\par\medskip
\indent For $0\le \textcolor{black}{n}\le N$ and $\eta''\in I_2(\eta,N-j,\textcolor{black}{n})$
with $\ell(\eta)-\ell(\eta'')\geq1$, we have
\[
 \Ht(\eta'')=\Ht(\eta)-N+j
       -N\bigl(\ell(\eta)-\ell(\eta'')-1\bigr)-(N-\textcolor{black}{n})\le H-N+j=\Ht(\gamma^-).
\]
Equality forces $\Ht(\eta)=H$, $\textcolor{black}{n}=N$, and
$\ell(\eta'')=\ell(\eta)-1\ge l-1=\ell(\gamma^-)$.
Such a term comes from a single bracket producing $h(N)$, followed
only by exchanges. Hence $\eta''$ is obtained by deleting one
root factor $a(j)$ from $\eta$ and belongs to $\Gamma^{(0)}$.
\textcolor{black}{A contribution at $X(\gamma^-)\bar u$ therefore comes from deleting $a(j)$ from $\eta=\gamma$.}

\par\medskip
\indent For $\eta'''\in I_3(\eta,N-j)$ with $\ell(\eta)-\ell(\eta''')\geq1$, we have
\[
 \Ht(\eta''')=\Ht(\eta)-N+j
       -N\bigl(\ell(\eta)-\ell(\eta''')\bigr)
       \le H-2N+j<H-N+j.
\]
These terms cannot contribute at $X(\gamma^-)\bar u$ either.

\textcolor{black}{Consequently, the coefficient of $X(\gamma^-)\bar u$ in $b(N-j)w$ is $\pm k\varphi(h(N))P_{\gamma}\neq 0$.} \textcolor{black}{As $\gamma^-$ has true height $H-N+j$ and length $l-1$, we have $b(N-j)w\notin M_I'(H-N+j,l-1)$. This proves \eqref{eq:critical-extraction} with $m=N-j$.}

\textcolor{black}{(2) Let $W$ be a nonzero submodule of $M_I$.  Clearly, $W$ is an $h(0)$-weight module. Choose a nonzero weight vector $w\in W$ with $H$ minimal such that $w\in M_I(H,l)\setminus M_I'(H,l)$ for some $l\ge0$.
 If $H>0$, \eqref{eq:critical-extraction} gives a nonzero weight vector $a(m)w$ in $W\cap M_I(H-m,l-1)$, which contradicts the choice of $H$. Thus $H=0$.}

 \textcolor{black}{If $\varepsilon=1$, then $H=0$ forces $l=0$. Thus $w$ is a nonzero element of
$W\cap\C[T(N-i)\mid i>0]\bar u$.}
\textcolor{black}{If $\varepsilon=0$, then $H=0$ gives $w=\sum_{s\in\{0,1\},\ t\in\Z_{\ge0}}P_{s,t}y(N)^sf(N)^t\bar u$, where only finitely many $P_{s,t}\in\C[T(N-i)\mid i>0]/I$ are nonzero. Indeed, exactly one $P_{s,t}$ is nonzero. }
\textcolor{black}{For the pair with $P_{s,t}\ne0$},  we have
\begin{equation}\label{eq:critical-zero-height}
\textcolor{black}{0\ne e(0)^t x(0)^s w=t!\varphi(h(N))^{t+s}P_{s,t}\bar u
 \in W\cap\C[T(N-i)\mid i>0]\bar u.}
\end{equation}

Assertion (3) follows from assertion (1), (2) and \eqref{eq:critical-zero-height} directly.
\end{proof}

\begin{theorem}\label{thm:critical-scalar-simplicity}
For every $\btheta\in\C^{\Z_{>0}}$, the quotient $\textcolor{black}{M(\varphi;\btheta)}$ is
irreducible and its space of singular vectors is $\C\bar u$.
\end{theorem}
\begin{proof}
\textcolor{black}{For $I=\mathfrak m_{\btheta}$, we have $M_I=\textcolor{black}{M(\varphi;\btheta)}$ and $\C[T(N-i)\mid i>0]\bar u=\C\bar u$.
By Lemma~\ref{lem:critical-root-descent}(2), every nonzero submodule
contains $\bar u$ and hence equals $\textcolor{black}{M(\varphi;\btheta)}$.
By Lemma~\ref{lem:critical-root-descent}(3),
the singular vectors are scalar multiples of $\bar u$.}
\end{proof}

\begin{lemma}\label{lem:critical-ideal-correspondence}
Every $\ghat$-submodule of $\Mhat$ is of the form
$U(\ghat)Iu=I\Mhat$ for a unique ideal \(I\) of \(\C[T(N-i)\mid i>0]\).
\end{lemma}
\begin{proof}
Let $W\subseteq\Mhat$ be a submodule and set
$I=\{P\in\C[T(N-i)\mid i>0]\mid Pu\in W\}$.
Note that $T(n)$ preserves $W$. Thus $I$ is an ideal and
\[
U(\ghat)Iu
=\bigoplus_{\gamma'\in\Gamma^{(0)}}X(\gamma')Iu\subseteq W.
\]
\textcolor{black}{If $U(\ghat)Iu$ is a proper submodule of $W$, Lemma~\ref{lem:critical-root-descent}(2) gives a nonzero $Q\bar u\in W/U(\ghat)Iu\subseteq M_I$, where $Q\in\C[T(N-i)\mid i>0]$ and $\bar u$ is the image of $u$ in $M_I$. Since $U(\ghat)Iu\subseteq W$, we have $Qu\in W$, so $Q\in I$. This contradicts $Q\bar u\ne0$. Thus $W=U(\ghat)Iu$. The uniqueness of $I$ follows from its definition.}
\end{proof}

\textcolor{black}{Let $V$ be a smooth module of level $-3/2$ and write $T_V(n)$ for the action of $T(n)$ on $V$. For $j,n\in\Z$ and $v\in V$,} we have
\begin{equation}\label{eq:sugawara-spectral-parity}
\begin{aligned}
 \textcolor{black}
 {T_{V^{\sigma_j}}(n)}
  &\textcolor{black}{=T_V(n),}\quad
  \textcolor{black}{T_{\Pi V}(n)(\Pi v)}
  &\textcolor{black}{=\Pi\bigl(T_V(n)v\bigr).}
\end{aligned}
\end{equation}

\textcolor{black}{Let $(N_1,N_2,r)$ be admissible, with $r=q+\varepsilon/2$, and let $\varphi=\varphi_{N_1,N_2,r}:S_{(N_1,N_2,r)}\to\C_{\bar0}$ be an even Lie superalgebra homomorphism with $\varphi(K)=-3/2$. Set $N=N_1+N_2+1$ and let $u$ be the canonical generator. For $\btheta\in\C^{\Z_{>0}}$, define}
\[
 \textcolor{black}{M(\varphi_{N_1,N_2,r};\btheta)
 =\Mhat(\varphi_{N_1,N_2,r})\bigg/
  \sum_{i>0}U(\ghat)\bigl(T(N-i)-\theta_i\bigr)u.}
\]

\begin{theorem}\label{thm:critical-simple-subquotients}
Assume
\(\varphi\bigl(h(N)\bigr)\ne0\) and \(\varphi(K)=-3/2.\)
For each $\btheta\in\C^{\Z_{>0}}$, the module
$M(\varphi_{N_1,N_2,r};\btheta)$ is irreducible. Every irreducible
$\ghat$-subquotient of $\Mhat(\varphi_{N_1,N_2,r})$ is isomorphic to
one of these modules, for a unique sequence $\btheta$.
\end{theorem}
\begin{proof}
{\color{black}
At the critical level, \eqref{eq:sugawara-spectral-parity} shows that spectral flow $\sigma_j, j\in\Z$, and parity reversal $\Pi$ intertwine the operators $T(N-i)$. Thus the reductions \eqref{eq:spectral-reduction} and \eqref{eq:normalized-affine-reduction} carry the defining submodule $\sum_{i>0}(T(N-i)-\theta_i)\Mhat(\varphi_{N_1,N_2,r})$ to the corresponding submodule for the same $\btheta$. It suffices to consider the standard case $(N_1,N_2,r)=(\varepsilon-1,N-\varepsilon,\varepsilon/2)$. Write $\varphi=\varphi_{\varepsilon-1,N-\varepsilon,\varepsilon/2}$. By Theorem~\ref{thm:critical-scalar-simplicity}, $M(\varphi;\btheta)$ is irreducible for every $\btheta$.

Let $V\subsetneq W$ be $\ghat$-submodules of $\Mhat$ such that $W/V$ is irreducible. Each $T(N-i)$ induces an even $\ghat$-endomorphism of $W/V$. Since $\ghat$ is countable-dimensional over $\C$, Schur's lemma for Lie superalgebras \cite[Lemma~2.1.3]{Gorelik2000} gives a unique scalar $\theta_i\in\C$ by which $T(N-i)$ acts on $W/V$.

By Lemma~\ref{lem:critical-ideal-correspondence}, we can write $W=U(\ghat)Iu$ and $V=U(\ghat)Ju$, where $J\subsetneq I$ are ideals of $\C[T(N-i)\mid i>0]$. Choose $P\in I\setminus J$. By the definition of $J$, we have $Pu\notin V$. Since $P$ commutes with the action of $\ghat$, the map
\[
 f:\Mhat\longrightarrow W/V,\qquad v\longmapsto Pv+V,
\]
is a nonzero even homomorphism. As $T(N-i)$ acts on $W/V$ by $\theta_i$ for each $i>0$, $f$ induces a nonzero homomorphism $M(\varphi;\btheta)\to W/V$. Both modules are irreducible, so this is an isomorphism.
}\end{proof}

\subsection{Isomorphisms}\label{subsec:affine-isomorphisms}

{\color{black}Fix two arbitrary admissible triples $(N_1,N_2,r)$ and $(N'_1,N'_2,r')$ and even Lie superalgebra homomorphisms
\[
 \varphi_{N_1,N_2,r}\colon S_{(N_1,N_2,r)}\to\C_{\bar0},\qquad
 \varphi'_{N'_1,N'_2,r'}\colon S_{(N'_1,N'_2,r')}\to\C_{\bar0}.
\]
Set $N=N_1+N_2+1$ and $N'=N'_1+N'_2+1$.
Suppose $\varphi_{N_1,N_2,r}(h(N))\ne0$ and $\varphi'_{N'_1,N'_2,r'}(h(N'))\ne0$.
Let $\btheta=(\theta_i)_{i>0}$ and $\btheta'=(\theta'_i)_{i>0}$ be sequences of complex numbers.}

\begin{theorem}\label{thm:affine-isomorphism-classification}
\begin{enumerate}[label=(\arabic*)]
\item We have $\Mhat(\varphi_{N_1,N_2,r})\cong
\Mhat(\varphi'_{N'_1,N'_2,r'})$ if and only if {\color{black}
\[
\begin{gathered}
N=N',\quad N_1-r=N'_1-r',\qquad N_2+r=N'_2+r',\\
\varphi_{N_1,N_2,r}(K)=\varphi'_{N'_1,N'_2,r'}(K),\quad \varphi_{N_1,N_2,r}(h(j))=\varphi'_{N'_1,N'_2,r'}(h(j))\quad(1\le j\le N),\\
 \varphi_{N_1,N_2,r}(h(0))+r=\varphi'_{N'_1,N'_2,r'}(h(0))+r',\qquad \textcolor{black}{r-r'\in2\Z}.
\end{gathered}
\]}
\item If $\varphi_{N_1,N_2,r}(K)=\varphi'_{N'_1,N'_2,r'}(K)=-3/2$, then
$M(\varphi_{N_1,N_2,r};\btheta)\cong
M(\varphi'_{N'_1,N'_2,r'};\btheta')$ if and only if the conditions
in (1) hold and $\theta_i=\theta'_i$ for every $i>0$.
\item If $\varphi'_{N'_1,N'_2,r'}(K)=-3/2$, then $\Mhat(\varphi_{N_1,N_2,r}) \ncong M(\varphi'_{N'_1,N'_2,r'};\btheta')$.
\end{enumerate}
\end{theorem}
\begin{proof}
{\color{black}\textbf{(1)} }Write $r=q+\varepsilon/2$ and $r'=q'+\varepsilon'/2$, with $q,q'\in\Z_{\ge0}$ and $\varepsilon,\varepsilon'\in\{0,1\}$. We first prove sufficiency. Set $j=N_1-q-\varepsilon+1$ and $j'=N'_1-q'-\varepsilon'+1$. By \eqref{eq:spectral-reduction} and \eqref{eq:normalized-affine-reduction},
\begin{equation}\label{eq:odd-cutoff-general}
\begin{aligned}
 \Mhat(\varphi_{N_1,N_2,r})
 &\cong \Mhat(\varphi_{q+\varepsilon-1,N-q-\varepsilon,r})^{\sigma_{-j}}\\
 &\cong \bigl(\Pi^q\Mhat(\varphi^{[q]}_{\varepsilon-1,N-\varepsilon,\varepsilon/2})\bigr)^{\sigma_{-j}}.
\end{aligned}
\end{equation}
{\color{black}The conditions in (1) imply $\varepsilon=\varepsilon'$, $j=j'$, $q-q'\in2\Z$ and
\[
 \varphi^{[q]}_{\varepsilon-1,N-\varepsilon,\varepsilon/2}
 =(\varphi')^{[q']}_{\varepsilon-1,N-\varepsilon,\varepsilon/2}.
\]
The desired isomorphism follows from Corollary~\ref{cor:fixed-homomorphism} and \eqref{eq:odd-cutoff-general}.

\begingroup
\setlength{\abovedisplayskip}{8pt plus 2pt minus 2pt}
\setlength{\belowdisplayskip}{8pt plus 2pt minus 2pt}
Conversely, suppose that $\Mhat(\varphi_{N_1,N_2,r})\cong\Mhat(\varphi'_{N'_1,N'_2,r'})$.
If $N_1-r>N'_1-r'$, then $e(2N'_1-2r'+2)$ annihilates a nonzero vector in $\Mhat(\varphi'_{N'_1,N'_2,r'})$ but acts injectively on $\Mhat(\varphi_{N_1,N_2,r})$ by the PBW theorem.
Thus $N_1-r=N'_1-r'$ by symmetry. Similarly, $f$ gives $N_2+r=N'_2+r'$. It~follows that $N=N'$, $\varepsilon=\varepsilon'$ and $j=j'$. By \eqref{eq:odd-cutoff-general}, we have
\[
 \Pi^q\Mhat\bigl(\varphi^{[q]}_{\varepsilon-1,N-\varepsilon,\varepsilon/2}\bigr)
 \cong
 \Pi^{q'}\Mhat\bigl((\varphi')^{[q']}_{\varepsilon-1,N-\varepsilon,\varepsilon/2}\bigr).
\]
As in the proof of Corollary~\ref{cor:fixed-homomorphism}, the image of $\Pi^q u$ is $\Pi^{q'}w$ for some nonzero singular vector $w$.
By Lemma~\ref{lem:root-annihilator-symbol}, $w$ is even. Hence $q-q'\in2\Z$.
Corollary~\ref{cor:fixed-homomorphism} now gives
\[
 \varphi^{[q]}_{\varepsilon-1,N-\varepsilon,\varepsilon/2}
 =(\varphi')^{[q']}_{\varepsilon-1,N-\varepsilon,\varepsilon/2}.
\]
The remaining conditions in (1) follow immediately.\endgroup}

{\color{black}\smallskip\noindent\textbf{(2)} The same comparison of the indices of $e$ and $f$ applies to the critical quotients by the $\Gamma^{(0)}$-basis of Lemma~\ref{lem:critical-coefficient-basis}.
For $s>0$, Lemma~\ref{lem:height-accounting} implies that $h(s)-\varphi'_{N'_1,N'_2,r'}(h(s))$ acts locally nilpotently on the second standard module and hence on its quotient.
Thus the corresponding $w$ is again singular and is a nonzero multiple of the canonical generator of the second standard quotient by Theorem~\ref{thm:critical-scalar-simplicity}.
This gives the conditions in (1). Each $T(N-i)$ acts by $\theta_i$, so $\theta_i=\theta'_i$ for all $i>0$.
Conversely, by \eqref{eq:sugawara-spectral-parity}, the isomorphism in (1) descends to the quotients when these scalars agree.}

\smallskip\noindent\textbf{(3)} An isomorphism would force the induced module to have critical level. It would then be reducible by Theorem~\ref{thm:general-simplicity}, whereas the quotient is simple by Theorem~\ref{thm:critical-simple-subquotients}.\qedhere
\end{proof}
\endgroup

\section{Modules over \texorpdfstring{$\gtilde$}{the extended algebra}}
\label{sec:extended}\label{sec:extended-modules}
\textcolor{black}{We now pass from $\ghat$ to $\gtilde$ by adjoining the derivation $d$. Starting with the modules studied in Section~3, we determine when the corresponding $\gtilde$-modules are simple and when they are isomorphic. We then consider tensor products with evaluation modules.}

{\color{black}Fix an admissible triple $(N_1,N_2,r)$ and set $N=N_1+N_2+1$. Let
$\varphi=\varphi_{N_1,N_2,r}:S_{(N_1,N_2,r)}\to\C_{\bar0}$ be an even Lie superalgebra homomorphism with $\varphi(h(N))\ne0$.
Recall from Section~\ref{subsec:general-construction} that, as vector spaces,
\[
 \Mtilde(\varphi)=\C[d]\otimes\Mhat(\varphi).
\]}

\subsection{Irreducibility}\label{subsec:extended-irreducibility}
{\color{black}
Let $u$ be the canonical generator of $\Mhat(\varphi)$. The Casimir operator $\Omega$ of \eqref{eq:general-affine-casimir} is well defined on $\Mtilde(\varphi)$ and commutes with the action of $U(\gtilde)$. By \eqref{eq:sugawara-operators}, its action on the singular vector $1\otimes u$ is
\begin{equation}\label{eq:casimir-on-generator}
\begin{aligned}
 \Omega(1\otimes u)
 &= (2\varphi(K)+3)d\otimes u+1\otimes\bigl(\tfrac12 h(0)^2+\tfrac12 h(0)+2f(0)e(0)+y(0)x(0)\bigr)u\\
&\quad+1\otimes\Bigl(\sum_{i=1}^{N_1}y(-i)x(i)-\sum_{i=1}^{N_2}x(-i)y(i)\Bigr)u\\
&\quad+1\otimes 2\Bigl(\sum_{i=1}^{2N_1-2r+1}f(-i)e(i)
+\sum_{i=1}^{N_2-N_1+2r-1}e(-i)f(i)\Bigr)u\\
&\quad+1\otimes\sum_{i=1}^N h(-i)h(i)u.
\end{aligned}
\end{equation}
A sum with upper limit less than $1$ is understood to be empty.}

For $\lambda\in\C$, set
\[
\Mtilde(\varphi,\lambda)=\Mtilde(\varphi)/(\Omega-\lambda)\Mtilde(\varphi).
\]

\begin{theorem}\label{thm:extended-noncritical}
Suppose $\varphi(K)\ne-3/2$. The irreducible $\gtilde$-subquotients of
$\Mtilde(\varphi)$ are precisely the modules $\Mtilde(\varphi,\lambda)$,
up to isomorphism, with $\lambda\in\C$.
\end{theorem}
\begin{proof}
{\color{black}
Fix $\lambda\in\C$. Note that  $\Mtilde(\varphi)=\bigoplus_{j\ge0}d^j\otimes\Mhat(\varphi)$ as a vector
space. Since $T(0)$ preserves $1\otimes\Mhat(\varphi)$ and commutes with $d$,
the identity $\Omega=(2\varphi(K)+3)d+T(0)$ gives
\[
 \Mtilde(\varphi)
 =\bigoplus_{j\ge0}(\Omega-\lambda)^j(1\otimes\Mhat(\varphi)).
\]
Thus the quotient map
$\Mtilde(\varphi)\to\Mtilde(\varphi,\lambda)$ restricts to an isomorphism
$1\otimes\Mhat(\varphi)\to\Mtilde(\varphi,\lambda)$ of $\ghat$-modules.
By Theorem~\ref{thm:general-simplicity}, $\Mtilde(\varphi,\lambda)$ is
irreducible as a $\ghat$-module, hence as a $\gtilde$-module.

Conversely, write $W=L/J$ for an irreducible $\gtilde$-subquotient of
$\Mtilde(\varphi)$.
Since $W$ is at most countable-dimensional by the PBW Theorem and $\Omega$ is an even
$\gtilde$-module endomorphism of $W$, Schur's lemma gives
$\Omega|_W=\lambda\operatorname{id}_W$ for some $\lambda\in\C$. Note that $W$ is irreducible as a $\ghat$-module, since any $\ghat$-submodule of $W$ is stable under the action of $(2\varphi(K)+3)d=\lambda-T(0)$.

Fix this $\lambda$, and define
\[
 F_j=\bigoplus_{i=0}^{j}(\Omega-\lambda)^i(1\otimes\Mhat(\varphi)),
 \qquad F_{-1}=0,
\]
which inducecs a $\ghat$-module isomorphism
$\Mhat(\varphi)\to F_j/F_{j-1}$ given by
$v\mapsto(\Omega-\lambda)^j(1\otimes v)$.
Choose the least $j$ such that $L\cap F_j\not\subseteq J$. Then
$L\cap F_{j-1}\subseteq J$. The inclusion $L\cap F_j\hookrightarrow F_j$ induces the injective
$\ghat$-module homomorphism
\[
 (L\cap F_j)/(L\cap F_{j-1})\longrightarrow F_j/F_{j-1},
 \qquad v+(L\cap F_{j-1})\longmapsto v+F_{j-1}.
\]
This map is nonzero by the choice of $j$, and hence an isomorphism since $F_j/F_{j-1}$ is simple.
On the other hand, the quotient map $L\to W=L/J$ induces
another $\ghat$-module homomorphism
\[
 (L\cap F_j)/(L\cap F_{j-1})\longrightarrow W,
 \qquad v+(L\cap F_{j-1})\longmapsto v+J,
\]
which is also nonzero and hence isomorphic.
Combining all the $\ghat$-module isomorphisms above, we obtain a $\ghat$-module isomorphism
$\Mhat(\varphi)\to W$, which extends to a surjective $\gtilde$-module homomorphism
$\Mtilde(\varphi)\to W$ by the universal property of induction.
Noticing $(\Omega-\lambda)W=0$,
we obtain an induced $\gtilde$-module homomorphism
$\Mtilde(\varphi,\lambda)\to W$ is surjective and hence an isomorphism.}
\end{proof}

From the proof of Theorem~\ref{thm:extended-noncritical}, we have the following obvious corollary.

\begin{corollary}\label{cor:extended-noncritical}
Suppose $\varphi(K)\ne-3/2$ and let $\lambda\in\C$. The restriction of $\Mtilde(\varphi,\lambda)$ to $\ghat$ is $\Mhat(\varphi)$. Under this identification, we have $d=(\lambda-T(0))/(2\varphi(K)+3)$.
\end{corollary}

{\color{black}Now suppose $\varphi(K)=-3/2$. For $\btheta=(\theta_i)_{i>0}\in\C^{\Z_{>0}}$, set
\[
 \Mtilde(\varphi;\btheta)=U(\gtilde)\otimes_{U(\ghat)}M(\varphi;\btheta).
\]
As a vector space, $\Mtilde(\varphi;\btheta)\cong\C[d]\otimes M(\varphi;\btheta)$. Let $\bar u$ be the image of $u$ in $M(\varphi;\btheta)$. Then $1\otimes\bar u$ generates $\Mtilde(\varphi;\btheta)$.}

\begin{lemma}\label{lem:critical-positive-scalar}
{\color{black}Suppose $\varphi(K)=-3/2$. For every $v\in M(\varphi;\btheta)$, we have
\[
 T(2N)v=\frac{1}{2}\varphi(h(N))^2v.
\]
For $P\in\C[t]$, the action of $T(2N)$ on $\Mtilde(\varphi;\btheta)$ is given by}
\begin{equation}\label{eq:critical-shift}
 T(2N)\bigl(P(d)\otimes v\bigr)=\frac{1}{2}{\color{black}\varphi(h(N))}^2 P(d-2N)\otimes v.
\end{equation}
Consequently
\begin{equation}\label{eq:critical-constant-kernel}
 {\color{black} \ker_{\Mtilde(\varphi;\btheta)}\bigl(T(2N)-\frac{1}{2}{\color{black}\varphi(h(N))}^2\bigr)=1\otimes M(\varphi;\btheta).}
\end{equation}
\end{lemma}
\begin{proof}
{\color{black}
By a straightforward calculation using \eqref{eq:sugawara-operators}, we deduce}
$T(2N)\bar u=\frac12 {\color{black}\varphi(h(N))}^2 \bar u$.
{\color{black}Since $\bar u$ generates {\color{black} $M(\varphi;\btheta)$} and $T(2N)$ commutes with $\ghat$, this gives the scalar action of $T(2N)$. {\color{black} By the definition of $d$, we have $T(2N)d=(d-2N)T(2N)$, which gives \eqref{eq:critical-shift}
and \eqref{eq:critical-constant-kernel}.}}.
\end{proof}

\begin{theorem}\label{thm:extended-critical}
{\color{black} Suppose  ${\color{black}\varphi(h(N))}\neq 0$ and $\varphi(K)=-3/2$. Then $\Mtilde(\varphi;\btheta)$ is an irreducible $\gtilde$-module for every $\btheta$.}
\end{theorem}
\begin{proof}
{\color{black}{\color{black}  For a nonzero $\gtilde$-submodule $W$ of $\Mtilde(\varphi;\btheta)$, choose}}
\[
 0\ne w=\sum_{j=0}^m d^j\otimes v_j\in W,\qquad v_m\ne0.
\]
{\color{black}By \eqref{eq:critical-shift}, we have}
\[
 0\ne(T(2N)-\frac{1}{2}{\color{black}\varphi(h(N))^2})^m w
   =(-1)^{m}N^m{\color{black}\varphi(h(N))^{2m}} m!\,(1\otimes v_m)\in W\cap{\color{black} \bigl(1\otimes M(\varphi;\btheta)\bigr).}
\]
{\color{black}{\color{black} By Theorem~\ref{thm:critical-simple-subquotients}, $M(\varphi;\btheta)$ is simple over $\ghat$, so $W$ contains $1\otimes M(\varphi;\btheta)$. Since $W$ is also stable under $d$, $W=\Mtilde(\varphi;\btheta)$.}}
\end{proof}

\begin{proposition}\label{prop:extended-critical-singular}
Suppose $\varphi(K)=-3/2$. The singular vectors of
{\color{black} $\Mtilde(\varphi;\btheta)$ relative to $S_{(N_1,N_2,r)}$ and $\varphi$ are precisely the elements of $\C(1\otimes \bar u)$.}
\end{proposition}
\begin{proof}
{\color{black}Let $w$ be a singular vector. As in Lemma~\ref{lem:critical-positive-scalar}, we have
$T(2N)w=\tfrac12\varphi(h(N))^2w$.
By \eqref{eq:critical-constant-kernel}, $w=1\otimes v$ for some singular vector $v\in M(\varphi;\btheta)$.
After the twist in \eqref{eq:spectral-reduction}, apply the successive changes of generator in the proof of Proposition~\ref{prop:osp-takiff-odd-cutoff} to both $v$ and $\bar u$. Each step sends singular vectors to singular vectors for the next triple and is reversible up to the nonzero scalar $\varphi(h(N))$. In the standard case all singular vectors are proportional by Theorem~\ref{thm:critical-scalar-simplicity}. The same holds in the present case. Thus $v\in\C\bar u$. Conversely, $1\otimes\bar u$ is singular.}
\end{proof}

\subsection{Isomorphisms}\label{subsec:extended-isomorphisms}
We retain the notation and assumptions of Subsection~\ref{subsec:affine-isomorphisms}.
\begin{theorem}\label{thm:extended-isomorphisms}
\begin{enumerate}[label=(\arabic*)]
\item Suppose $\varphi_{N_1,N_2,r}(K)\ne-3/2$ and $\varphi'_{N'_1,N'_2,r'}(K)\ne-3/2$. For $\lambda,\lambda'\in\C$, we have
\[
 \Mtilde(\varphi_{N_1,N_2,r},\lambda)\cong\Mtilde(\varphi'_{N'_1,N'_2,r'},\lambda')
\]
if and only if the conditions in Theorem~\ref{thm:affine-isomorphism-classification}(1) hold and $\lambda=\lambda'$.
\item Suppose $\varphi_{N_1,N_2,r}(K)=\varphi'_{N'_1,N'_2,r'}(K)=-3/2$. Then
\[
 \Mtilde(\varphi_{N_1,N_2,r};\btheta)\cong\Mtilde(\varphi'_{N'_1,N'_2,r'};\btheta')
\]
if and only if the conditions in Theorem~\ref{thm:affine-isomorphism-classification}(1) hold and $\theta_i=\theta'_i$ for all $i>0$.
\item Suppose $\varphi_{N_1,N_2,r}(K)\ne-3/2$ and $\varphi'_{N'_1,N'_2,r'}(K)=-3/2$. For any $\lambda\in\C$, we have
\[
 \Mtilde(\varphi_{N_1,N_2,r},\lambda)\ncong\Mtilde(\varphi'_{N'_1,N'_2,r'};\btheta').
\]
\end{enumerate}
\end{theorem}
\begin{proof}
{\color{black}(1) An isomorphism forces $\lambda=\lambda'$ since it commutes with $\Omega$.
For $\lambda=\lambda'$, Corollary~\ref{cor:extended-noncritical} gives
\[
 \Mtilde(\varphi_{N_1,N_2,r},\lambda)\cong\Mtilde(\varphi'_{N'_1,N'_2,r'},\lambda')
 \quad\Longleftrightarrow\quad
 \Mhat(\varphi_{N_1,N_2,r})\cong\Mhat(\varphi'_{N'_1,N'_2,r'}).
\]
The assertion follows from Theorem~\ref{thm:affine-isomorphism-classification}(1).}

{\color{black} (2) By the proof of Theorem~\ref{thm:extended-critical}, $1\otimes M(\varphi_{N_1,N_2,r};\btheta)$ is the unique simple $\ghat$-submodule of $\Mtilde(\varphi_{N_1,N_2,r};\btheta)$. Thus an isomorphism of the extended modules restricts to an isomorphism
\[
 M(\varphi_{N_1,N_2,r};\btheta)\cong M(\varphi'_{N'_1,N'_2,r'};\btheta')
\]
of $\ghat$-modules. Conversely, any such isomorphism extends by induction. The assertion follows from Theorem~\ref{thm:affine-isomorphism-classification}(2).}

(3) The central element $K$ acts by different scalars on the two modules.
\end{proof}

\subsection{Evaluation tensor products}\label{subsec:evaluation}
{\color{black}Following \cite[Subsection~4.3]{FGXZ2025}, we consider tensor products with evaluation modules. We adapt the arguments of \cite[Lemma~3.3 and Theorem~3.4]{GZ2026} to $\g=\osp$.}

Let $\ell\ge1$, $\mathbf c=(c_1,\ldots,c_\ell)\in(\C^\times)^\ell$ and $\boldsymbol\mu=(\mu_1,\ldots,\mu_\ell)\in\C^\ell$, where the $c_s$ are pairwise distinct.
For $1\le s\le\ell$, let $V(\mu_s)$ be the simple highest weight $\osp$-module of highest $h$-weight $\mu_s$ with an even highest-weight vector $v_{\mu_s}$. Set
\[
 E(\boldsymbol\mu,\mathbf c)=V(\mu_1)\otimes\cdots\otimes V(\mu_\ell).
\]
{\color{black}
For $a\in\g$ and $1\le s\le\ell$, let $a^{(s)}$ denote the image of $a$ in the $s$-th summand of $\g^{\oplus\ell}$.
For homogeneous $a$ and $v_i\in V(\mu_i)$, we have
\[
 a^{(s)}(v_1\otimes\cdots\otimes v_\ell)
 =(-1)^{|a|\sum_{i=1}^{s-1}|v_i|}
   v_1\otimes\cdots\otimes av_s\otimes\cdots\otimes v_\ell.
\]
Then $E(\boldsymbol\mu,\mathbf c)$ becomes a $\ghat$-module with $K$ acting trivially and
\begin{equation}\label{eq:evaluation-action}
 a(n)v=\sum_{s=1}^{\ell}c_s^n a^{(s)}v,
 \qquad a\in\g,\quad n\in\Z,\quad v\in E(\boldsymbol\mu,\mathbf c).
\end{equation}
By the PBW theorem, the nonzero vectors $y^{j_s}v_{\mu_s}$, $j_s\ge0$, form a homogeneous basis of $V(\mu_s)$ with distinct $h$-weights $\mu_s-j_s$.
Since $U(\g)$ has a countable basis, successive applications of \cite[Lemma~2.2(3)]{XL2021} give the simplicity of $E(\boldsymbol\mu,\mathbf c)$ over $\g^{\oplus\ell}$.}

\Needspace{5\baselineskip}
\begin{lemma}\label{lem:eval-smooth}
{\color{black}Let $V$ be a simple smooth $\ghat$-module. Then $E(\boldsymbol\mu,\mathbf c)\otimes V$ is a simple $\ghat$-module.}
\end{lemma}
\begin{proof}
{\color{black}
By \cite[Lemma~2.2(3)]{XL2021} and the signed flip $v\otimes u\mapsto(-1)^{|u||v|}u\otimes v$, we may successively tensor $V$ on the left by the strictly simple modules $V(\mu_s)$ for $s=\ell,\ldots,1$. Thus $E(\boldsymbol\mu,\mathbf c)\otimes V=V(\mu_1)\otimes\cdots\otimes V(\mu_\ell)\otimes V$ is simple over $\g^{\oplus\ell}\oplus\ghat$.
For homogeneous $a\in\g$, $u\in E(\boldsymbol\mu,\mathbf c)$ and $v\in V$, the two summands act by
\begin{align*}
 (a^{(s)}\otimes1)(u\otimes v)&=a^{(s)}u\otimes v,\\
 (1\otimes a(n))(u\otimes v)&=(-1)^{|a||u|}u\otimes a(n)v.
\end{align*}
Thus the diagonal action of $a(n)$ on $E(\boldsymbol\mu,\mathbf c)\otimes V$ is given by $\sum_{s=1}^\ell c_s^n(a^{(s)}\otimes1)+1\otimes a(n)$.
Let $W$ be a nonzero submodule for the diagonal action. For any $w\in W$, write $w=\sum_i u_i\otimes v_i$ with $u_i\in E(\boldsymbol\mu,\mathbf c)$ and $v_i\in V$ homogeneous. By smoothness, choose $m\ge1$ such that $\ghat_{\ge m}v_i=0$ for all $i$. Since the $c_k$ are distinct and nonzero, for each $s$ there is a polynomial $P_s\in t^m\C[t]$ with $P_s(c_k)=\delta_{sk}$. Thus
\[
 (a^{(s)}\otimes 1)w=(a\otimes P_s(t))w\in W.
\]
Subtracting $\sum_s c_s^n(a^{(s)}\otimes 1)w$ from $a(n)w$ gives $(1\otimes a(n))w\in W$. Also $Kw=(1\otimes K)w$. Hence $W$ is stable under both summands of $\g^{\oplus\ell}\oplus\ghat$, and $W=E(\boldsymbol\mu,\mathbf c)\otimes V$.}
\end{proof}

For a $\ghat$-module $V$, write
\[
 \operatorname{Ind}_{\ghat}^{\gtilde} V=U(\gtilde)\otimes_{U(\ghat)}V.
\]
\begin{theorem}\label{cor:evaluation-new-families}
{\color{black}
Let $(N_1,N_2,r)$ be admissible, $N=N_1+N_2+1$, and let
$\varphi:S_{(N_1,N_2,r)}\to\C_{\bar0}$ be an even Lie superalgebra homomorphism with $\varphi(h(N))\ne0$.
Let $E(\boldsymbol\mu,\mathbf c)$ be as above.
\begin{enumerate}
\item For $\varphi(K)\ne-3/2$, $\operatorname{Ind}_{\ghat}^{\gtilde}(E(\boldsymbol\mu,\mathbf c)\otimes\Mhat(\varphi))$ is a simple $\gtilde$-module {\color{black}if and only if $\mu_s\ne0$ for some~$s$}.
\item For $\varphi(K)=-3/2$, $\operatorname{Ind}_{\ghat}^{\gtilde}(E(\boldsymbol\mu,\mathbf c)\otimes M(\varphi;\btheta))$ is a simple $\gtilde$-module for every $\btheta\in\C^{\Z_{>0}}$.
\end{enumerate}}
\end{theorem}
\begin{proof}
{\color{black}
Let $V=\Mhat(\varphi)$ in (1) and $V=M(\varphi;\btheta)$ in (2). By Theorems~\ref{thm:general-simplicity} and~\ref{thm:critical-simple-subquotients} and Section~\ref{subsec:general-construction}, $V$ is a simple smooth $\ghat$-module. Hence $E(\boldsymbol\mu,\mathbf c)\otimes V$ is simple over $\ghat$ by Lemma~\ref{lem:eval-smooth}.
If all $\mu_s$ vanish, then $E(\boldsymbol\mu,\mathbf c)\cong\C_{\bar0}$. In (1) the induced module $\Mtilde(\varphi)$ has a nonzero proper quotient $\Mtilde(\varphi,\lambda)$ for every $\lambda\in\C$ by the proof of Theorem~\ref{thm:extended-noncritical}. In (2) the assertion follows from Theorem~\ref{thm:extended-critical}.

Fix $s$ with $\mu_s\ne0$ and let $W$ be a nonzero $\gtilde$-submodule of $\operatorname{Ind}_{\ghat}^{\gtilde}(E(\boldsymbol\mu,\mathbf c)\otimes V)$. Since $a(n)d=(d-n)a(n)$, we have in the tensor product over $U(\ghat)$
\begin{equation}\label{eq:evaluation-d-action}
 a(n)(d^j\otimes z)=(d-n)^j a(n)\otimes z=(d-n)^j\otimes a(n)z
\end{equation}
for $a\in\g$, $n\in\Z$, $j\ge0$ and $z\in E(\boldsymbol\mu,\mathbf c)\otimes V$.
By the PBW theorem, we may choose $n\ge0$ minimal such that
\[
 0\ne w=\sum_{j=0}^n d^j\otimes w_j\in W,\qquad w_j\in E(\boldsymbol\mu,\mathbf c)\otimes V.
\]
By \eqref{eq:evaluation-d-action} and $[K,d]=0$, the map
\[
 W\cap\bigoplus_{j=0}^n d^j\otimes(E(\boldsymbol\mu,\mathbf c)\otimes V)\longrightarrow E(\boldsymbol\mu,\mathbf c)\otimes V,\qquad w\longmapsto w_n,
\]
is a nonzero $\ghat$-module homomorphism, hence surjective. We may therefore take $w_n=(v_{\mu_1}\otimes\cdots\otimes v_{\mu_\ell})\otimes v$ with $0\ne v\in V$.

Suppose $n>0$. Choose $m\ge1$ so that $\ghat_{\ge m}$ annihilates the vectors in $V$ occurring in fixed expressions for $w_n$ and $w_{n-1}$ as sums of simple tensors. With $P_s$ as in the proof of Lemma~\ref{lem:eval-smooth} for this $m$, set $Q(t)=(t-c_s)P_s(t)^2$. Then $Q,tQ'\in t^m\C[t]$, $Q(c_k)=0$ and $Q'(c_k)=\delta_{sk}$. Thus $h\otimes Q(t)$ annihilates $w_n$ and $w_{n-1}$, while $(h\otimes tQ'(t))w_n=c_s\mu_s w_n$.
By \eqref{eq:evaluation-d-action}, the coefficient of $d^n$ in $(h\otimes Q(t))w$ is zero and that of $d^{n-1}$ is
\[
 (h\otimes Q(t))w_{n-1}-n(h\otimes tQ'(t))w_n=-nc_s\mu_s w_n\ne0.
\]
This contradicts the minimality of $n$. Thus $n=0$, and surjectivity gives $1\otimes(E(\boldsymbol\mu,\mathbf c)\otimes V)\subseteq W$. Since this subspace generates the induced module, $W=\operatorname{Ind}_{\ghat}^{\gtilde}(E(\boldsymbol\mu,\mathbf c)\otimes V)$.}
\end{proof}

\section{Wakimoto modules and the Miura map}
\label{sec:wakimoto}
Adamovi\'c and Pedi\'c Tomi\'c~\cite[Theorems~5.1 and~6.2]{APT2026} realized the $\widehat{\mathfrak{sl}}_2$-modules of~\cite{FGXZ2025} at noncritical levels and their simple quotients at the critical level as Wakimoto modules. We give a Wakimoto realization of both standard $\ghat$-modules of Section~\ref{subsec:standard-singular} for $\varphi(h(N))\ne0$ at every level. At the critical level we also determine the action on their simple quotients. For related highest weight modules, see~\cite{CHT2024}.

{\color{black}Genra, Iwane, and Nakatsuka~\cite[Corollary~4.9, Proposition~4.10, and \S4.4]{GIN2026} give the general Wakimoto embedding at every level and record the free-field formulas for $\mathfrak{osp}(1|2)$. Our focus here is the realization of the two standard induced smooth modules with $\varphi(h(N))\ne0$ and of their simple quotients at the critical level.}

\subsection{Wakimoto realizations}\label{subsec:wakimoto}
Fix $N\ge1$ and $\varepsilon\in\{0,1\}$. As in Section~\ref{subsec:standard-singular}, let
$S=S_{(\varepsilon-1,N-\varepsilon,\varepsilon/2)}$ and let $\varphi=\varphi_{\varepsilon-1,N-\varepsilon,\varepsilon/2}:S\to\C_{\bar0}$ be an even Lie superalgebra homomorphism. Set $\kappa=\varphi(K)$. Recall that $\varphi(h(j))=0$ for $j>N$.

The $\beta\gamma$ and $bc$ ghost algebras~\cite[Section~3]{Wood2020} have even generators $\beta_m,\gamma_m$ and odd generators $b_m,c_m$, $m\in\Z$, with nonzero supercommutators
\[
 [\gamma_m,\beta_n]=\delta_{m+n,0},\qquad [b_m,c_n]=\delta_{m+n,0}.
\]

Let $\mathcal F_\varepsilon$ be the ghost Fock module generated by an even vector $\omega_\varepsilon$ subject to
\[
 \beta_m\omega_\varepsilon=b_m\omega_\varepsilon=0\quad(m\ge\varepsilon),\qquad
 \gamma_m\omega_\varepsilon=c_m\omega_\varepsilon=0\quad(m\ge1-\varepsilon).
\]
For both values of $\varepsilon$ the $bc$ system is in the Neveu--Schwarz sector. Here $\varepsilon=2r$ specifies which generators of index zero annihilate $\omega_\varepsilon$. In the notation of~\cite{Wood2020},
\[
\begin{aligned}
 \mathcal F_0&\cong\mathcal G^+\otimes F^{\mathrm{NS}},&
 \omega_0&\longmapsto\Omega\otimes|\mathrm{NS}\rangle,\\
 \mathcal F_1&\cong\mathcal G^-\otimes\Pi F^{\mathrm{NS}},&
 \omega_1&\longmapsto\omega\otimes\Pi(c_0|\mathrm{NS}\rangle).
\end{aligned}
\]
The parity reversal in the second line makes the image of $\omega_1$ even.

Let $\mathfrak H=\bigoplus_{m\in\Z}\C a_m\oplus\C K_{\mathrm H}$ be the rank-one Heisenberg Lie algebra with
\[
 [a_m,a_n]=m\delta_{m+n,0}K_{\mathrm H},\qquad [K_{\mathrm H},a_m]=0.
\]
Let $\C v_\varphi$ be the one-dimensional module for the abelian subalgebra $\mathfrak H_{\ge0}=\bigoplus_{m\ge0}\C a_m\oplus\C K_{\mathrm H}$, where $v_\varphi$ is even and
\[
 K_{\mathrm H}v_\varphi=(2\kappa+3)v_\varphi,\qquad
 a_m v_\varphi=\bigl(\varphi(h(m))-\varepsilon\delta_{m,0}\bigr)v_\varphi\quad(m\ge0).
\]
For the induced Heisenberg module the PBW theorem gives
\[
 \mathcal H_{N,\varepsilon}(\varphi)
 =U(\mathfrak H)\otimes_{U(\mathfrak H_{\ge0})}\C v_\varphi
 \cong\C[a_{-1},a_{-2},\ldots]v_\varphi
 \qquad\text{(as a vector space)},
\]
where $1\otimes v_\varphi$ is identified with $v_\varphi$. If $\varphi(h(N))\ne0$, this is a Whittaker module. For $m>0$,
\[
 a_m=m(2\kappa+3)\frac{\partial}{\partial a_{-m}}+\varphi(h(m)).
\]
Set
\[
 \mathcal W_{N,\varepsilon}(\varphi)=\mathcal F_\varepsilon\otimes\mathcal H_{N,\varepsilon}(\varphi),
 \qquad v=\omega_\varepsilon\otimes v_\varphi.
\]
The ghost generators act on $\mathcal F_\varepsilon$ and the $a_m$ on $\mathcal H_{N,\varepsilon}(\varphi)$. For either choice of $\varepsilon$, write $A(z)=A(z)_-+A(z)_+$, where
\[
\begin{alignedat}{3}
 A(z)_-&=\sum_{m<0} A_m z^{-m-1},\qquad & A(z)_+&=\sum_{m\ge0} A_m z^{-m-1} &\qquad &(A=a,\beta,b),\\
 A(z)_-&=\sum_{m\le0} A_m z^{-m}, & A(z)_+&=\sum_{m>0} A_m z^{-m} &&(A=\gamma,c).
\end{alignedat}
\]
For $A\in\{a,\beta,b,\gamma,c\}$ and a tuple $\nu=(j_1,\ldots,j_s)$ of integers, set
\[
 A_\nu=A_{j_1}\cdots A_{j_s},\qquad
 \nu-N=(j_1-N,\ldots,j_s-N),
\]
with the empty product equal to $1$.

For homogeneous fields we use the normal ordering convention of~\cite[Section~2]{CL2019},
\[
\begin{aligned}
 \normalorder{A(z)B(z)}&=A(z)_-B(z)+(-1)^{|A||B|}B(z)A(z)_+,\\
 \normalorder{A(z)B(z)C(z)}&=\normalorder{A(z)\bigl(\normalorder{B(z)C(z)}\bigr)}.
\end{aligned}
\]

The Wakimoto fields on $\mathcal W_{N,\varepsilon}(\varphi)$ are
\begin{equation}\label{eq:wakimoto-currents}
\begin{aligned}
 e(z)&=\beta(z),\qquad x(z)=b(z)+\normalorder{\beta(z)c(z)},\\
 h(z)&=a(z)+\normalorder{b(z)c(z)}+2\normalorder{\beta(z)\gamma(z)},\\
 y(z)&=(2\kappa+1)\partial_z c(z)+\normalorder{a(z)c(z)}
        +\normalorder{\gamma(z)b(z)}
        +\normalorder{\beta(z)\gamma(z)c(z)},\\
 f(z)&=-\normalorder{a(z)\gamma(z)}
        -\normalorder{\beta(z)\gamma(z)\gamma(z)}
        -\normalorder{\gamma(z)b(z)c(z)}\\
     &\quad-(\kappa+1)\normalorder{\partial_z c(z)c(z)}-\kappa\partial_z \gamma(z).
\end{aligned}
\end{equation}
{\color{black}
For $n\in\Z$, we expand the normal products and take the coefficient of $z^{-n-1}$ to obtain
\begin{equation}\label{eq:wakimoto-expansions}
\begin{aligned}
 e(n)&=\beta_n,\qquad x(n)=b_n+\sum_{i+j=n}\beta_i c_j,\\
 h(n)&=a_n+\sum_{\substack{i+j=n\\ i<0}}(b_i c_j+2\beta_i\gamma_j)
           +\sum_{\substack{i+j=n\\ i\ge0}}(2\gamma_j\beta_i-c_j b_i),\\
 y(n)&=-(2\kappa+1)n c_n+\sum_{i+j=n}(a_i c_j+\gamma_i b_j)\\
     &\quad+\sum_{\substack{i+j+k=n\\ i<0}}\beta_i\gamma_j c_k
           +\sum_{\substack{i+j+k=n\\ i\ge0}}\gamma_j c_k\beta_i,\\
 f(n)&=\kappa n\gamma_n+\sum_{i+j=n}\bigl((\kappa+1)i c_i c_j-a_i\gamma_j\bigr)\\
     &\quad-\sum_{\substack{i+j+k=n\\ i<0}}(\beta_i\gamma_j\gamma_k+\gamma_j b_i c_k)
           +\sum_{\substack{i+j+k=n\\ i\ge0}}(\gamma_j c_k b_i-\gamma_j\gamma_k\beta_i),
\end{aligned}
\end{equation}
where all summation indices are integers.\par}
These fields make $\mathcal W_{N,\varepsilon}(\varphi)$ a smooth $\ghat$-module of level $\kappa$. For $\kappa\ne-3/2$, the affine relations follow from~\cite[ Proposition~16]{Wood2020} by taking $a_m=\xi\alpha_m$, where $\xi^2=2\kappa+3$ and $[\alpha_m,\alpha_n]=m\delta_{m+n,0}$. On each fixed monomial the coefficient of $z^{-n-1}$ in each field is a finite sum and vanishes for $n$ sufficiently large, independently of $\kappa$. With the $\varphi(h(j))$ fixed, the formula for $a_m$ shows that these sums are polynomial in $\kappa$. Thus the relations hold also at $\kappa=-3/2$.

\begin{theorem}\label{thm:wakimoto-realization}
Suppose that $\varphi(h(N))\ne0$. At any level $\kappa$ there is an even $\ghat$-module isomorphism
\[
 \Mhat(\varphi)\longrightarrow\mathcal W_{N,\varepsilon}(\varphi),\qquad u\longmapsto v.
\]
It is also a weak $V^\kappa(\osp)$-module isomorphism. Moreover, $\mathcal W_{N,\varepsilon}(\varphi)$ is irreducible if and only if $\kappa\ne-3/2$.
\end{theorem}
\begin{proof}
The central elements $K$ and $K_{\mathrm H}$ act as $\kappa$ and $2\kappa+3$, respectively. By \eqref{eq:wakimoto-expansions},
\[
\begin{aligned}
 e(n)v&=x(n)v=0 &&(n\ge\varepsilon),\\
 h(n)v&=\varphi(h(n))v &&(n\ge0),\\
 y(n)v&=f(n)v=0 &&(n\ge N+1-\varepsilon).
\end{aligned}
\]
For $n=0$, we use $\gamma_0\beta_0v=c_0b_0v=\varepsilon v$ to obtain
\[
 h(0)v=(a_0+2\gamma_0\beta_0-c_0b_0)v=(a_0+\varepsilon)v=\varphi(h(0))v.
\]
Thus $gv=\varphi(g)v$ for all $g\in S$. By the universal property of induction, we obtain an even $\ghat$-module homomorphism
\[
 \Mhat(\varphi)\longrightarrow\mathcal W_{N,\varepsilon}(\varphi),\qquad X(\eta)u\longmapsto X(\eta)v,\quad \eta\in\Gamma.
\]

Next we show that $v$ generates $\mathcal W_{N,\varepsilon}(\varphi)$ as a $\ghat$-module. The vectors
\[
 Y(\eta)v:=\beta_{\eta_e}b_{\eta_x}a_{\eta_h}c_{\eta_y-N}\gamma_{\eta_f-N}v,
 \qquad \eta=(\eta_e,\eta_x,\eta_h,\eta_y,\eta_f)\in\Gamma,
\]
form a basis of $\mathcal W_{N,\varepsilon}(\varphi)$. We prove by induction on $H=\Ht(\eta)$ that
\(Y(\eta)v\in\Span_{\C}\{X(\eta')v\mid \eta'\in\Gamma,\ \Ht(\eta')\le H\}\).
If $H=0$ and $\varepsilon=1$, then $Y(\eta)v=v$. If $H=0$ and $\varepsilon=0$, then $Y(\eta)v=c_0^s\gamma_0^t v$ for some $s\in\{0,1\}$ and $t\ge0$. By \eqref{eq:wakimoto-expansions} with $n=N$, induction on $t$ gives
\[
 y(N)^s f(N)^t v=(-1)^t\varphi(h(N))^{s+t}Y(\eta)v.
\]

Let $H>0$. For $\bar\eta,\zeta\in\Gamma$ with $\Ht(\bar\eta)<H$, $\ell(\zeta)=1$ and $\Ht(\zeta)+\Ht(\bar\eta)=H$, the induction hypothesis and Lemma~\ref{lem:pbw-product} applied via the above homomorphism give
\[
 X(\zeta)Y(\bar\eta)v\in\Span_{\C}\{X(\eta')v\mid \eta'\in\Gamma,\ \Ht(\eta')\le H\}.
\]
In Cases~1--3, let $j$ be the first entry of the first nonempty component of $\eta$ and let $\bar\eta$ be obtained by deleting this entry. Then $\Ht(\bar\eta)=H-(N-j)<H$.

\Needspace{5\baselineskip}
\smallskip
\noindent\hspace*{2em}\textit{Case 1.} $\eta_e\ne\emptytuple$. By \eqref{eq:wakimoto-expansions},
\[
 Y(\eta)v=\beta_jY(\bar\eta)v=e(j)Y(\bar\eta)v.
\]
Here $X(\zeta)=e(j)$ with $\Ht(\zeta)=N-j$.

\Needspace{5\baselineskip}
\smallskip
\noindent\hspace*{2em}\textit{Case 2.} $\eta_e=\emptytuple$ and $\eta_x\ne\emptytuple$. By \eqref{eq:wakimoto-expansions},
\[
 Y(\eta)v=b_jY(\bar\eta)v
 =x(j)Y(\bar\eta)v-\sum_{p+q=j}\beta_p c_q Y(\bar\eta)v.
\]
Since $\Ht(\bar\eta)+N-j=H$, taking $X(\zeta)=x(j)$ in the above inclusion shows that the first term lies in the required span. For $p+q=j$, suppose first that $p<\varepsilon$ and $q<1-\varepsilon$. Reordering $\beta_p c_qY(\bar\eta)v$ gives zero or, up to sign, a basis vector of true height $\Ht(\bar\eta)+N-p-q=H$. This vector contains $\beta_p$, so Case~1 applies.

In the remaining terms, exactly one of $p\ge\varepsilon$ and $q\ge1-\varepsilon$ holds since $p+q=j\le\varepsilon-1\le0$. If $p\ge\varepsilon$, then $\beta_pv=0$ and $[\beta_p,\gamma_{-p}]=-1$, so each nonzero term replaces one $\gamma_{-p}$ in $Y(\bar\eta)$ by $c_q$. If $q\ge1-\varepsilon$, then $c_qv=0$ and $c_qb_{-q}+b_{-q}c_q=1$, so each nonzero term replaces $b_{-q}$ by $\beta_p$. In either case the true height is
\[
 \Ht(\bar\eta)-p-q=H-N<H,
\]
and the induction hypothesis applies.

\Needspace{5\baselineskip}
\smallskip
\noindent\hspace*{2em}\textit{Case 3.} $\eta_e=\eta_x=\emptytuple$ and $\eta_h\ne\emptytuple$. Since $j<0$, \eqref{eq:wakimoto-expansions} gives
\[
 Y(\eta)v=h(j)Y(\bar\eta)v-\sum_{p+q=j}(b_pc_q+2\beta_p\gamma_q)Y(\bar\eta)v.
\]
As in Case~2, the terms of true height $H$ in the sum contain a $\beta$ or $b$ factor. These terms are covered by Cases~1 and~2, and the others by induction.

\Needspace{5\baselineskip}
\smallskip
\noindent\hspace*{2em}\textit{Case 4.} $\eta_e=\eta_x=\eta_h=\emptytuple$. Since $H>0$, some subscript in $Y(\eta)$ is negative. Choose the first $c_j$ with $j<0$ if one occurs, and otherwise a $\gamma_j$ with $j<0$. Delete $N+j$ from $\eta_y$ or $\eta_f$, respectively, to obtain $\bar\eta$. Then $\Ht(\bar\eta)=H+j<H$. Modulo the span of the $Y(\eta')v$ of smaller true height and those of true height $H$ covered by Cases~1--3, \eqref{eq:wakimoto-expansions} gives, respectively,
\[
\begin{aligned}
 y(N+j)Y(\bar\eta)v&\equiv \varphi(h(N))Y(\eta)v,\\
 f(N+j)Y(\bar\eta)v&\equiv-\varphi(h(N))Y(\eta)v.
\end{aligned}
\]
Indeed, the terms involving only $c$ and $\gamma$ have true height $H-N$. A contraction lowers the true height by $N$, and replacing $a_i$ by its scalar for $0\le i<N$ lowers it by $N-i$. Thus only $a_Nc_j$ and $-a_N\gamma_j$ contribute to the respective congruences. Since $\Ht(\bar\eta)-j=H$ and $\varphi(h(N))\ne0$, the assertion follows. This completes the induction. Hence $\mathcal W_{N,\varepsilon}(\varphi)=U(\ghat)v$, and the homomorphism is surjective.

\Needspace{6\baselineskip}
It remains to prove injectivity. By \eqref{eq:wakimoto-expansions}, for $j\in\Z$ we have
\[
 [h(0),\beta_j]=2\beta_j,\quad [h(0),b_j]=b_j,\quad [h(0),a_j]=0,\quad
 [h(0),c_j]=-c_j,\quad [h(0),\gamma_j]=-2\gamma_j.
\]
Thus $Y(\eta)v$ and $X(\eta)u$ have the same $h(0)$-weight
$\varphi(h(0))+2\ell(\eta_e)+\ell(\eta_x)-\ell(\eta_y)-2\ell(\eta_f)$.

Fix an $h(0)$-weight and $H\in\Z_{\ge0}$. Only finitely many $Y(\eta)v$ of this weight satisfy $\Ht(\eta)\le H$. Indeed, all entries of $\eta$ lie in $[N-H,N]$ and $\ell(\eta_e)+\ell(\eta_x)+\ell(\eta_h)\le H$. Once $\eta_e$ and $\eta_x$ are fixed, the weight determines $\ell(\eta_y)+2\ell(\eta_f)$. Projecting the inclusion proved above onto this weight space, we see that these $Y(\eta)v$ lie in the span of the corresponding $X(\eta)v$. Since the former are linearly independent and the two families have the same finite cardinality, the latter are linearly independent as well. As the weight and $H$ are arbitrary, this proves injectivity.

The remaining assertions follow from Section~\ref{subsec:general-vertex} and Theorem~\ref{thm:standard-simplicity}.
\end{proof}

For an admissible triple $(N_1,N_2,r)$ with $N_1+N_2+1=N$ and $r=q+\varepsilon/2$, $q\in\Z_{\ge0}$, let $\varphi_{N_1,N_2,r}\colon S_{(N_1,N_2,r)}\to\C_{\bar0}$ be an even Lie superalgebra homomorphism with $\varphi_{N_1,N_2,r}(K)=\kappa$ and $\varphi_{N_1,N_2,r}(h(N))\ne0$. Taking $i=N_1-q-\varepsilon+1$ in \eqref{eq:spectral-reduction} and applying \eqref{eq:normalized-affine-reduction} and Theorem~\ref{thm:wakimoto-realization}, we obtain
\[
 \Mhat(\varphi_{N_1,N_2,r})^{\sigma_i}\cong\Pi^q\mathcal W_{N,\varepsilon}(\varphi'),
\]
where $\varphi'\colon S_{(\varepsilon-1,N-\varepsilon,\varepsilon/2)}\to\C_{\bar0}$ is the even Lie superalgebra homomorphism determined by $\varphi'(K)=\kappa$ and
\[
 \varphi'(h(j))=\varphi_{N_1,N_2,r}(h(j))+(2i\kappa+q)\delta_{j,0}\qquad(0\le j\le N).
\]
Here spectral flow adds $2i\kappa$ to the $h(0)$-weight and each change of cyclic vector adds $1$.

\subsection{The Miura map at the critical level}
Let $\varphi=\varphi_{\varepsilon-1,N-\varepsilon,\varepsilon/2}$ as in Section~\ref{subsec:wakimoto}. On $\mathcal W_{N,\varepsilon}(\varphi)$ the Sugawara field has the form
\begin{equation}\label{eq:wakimoto-sugawara-image}
 T(z)=\frac12\normalorder{a(z)^2}-\frac12\partial_z a(z)
       -(2\kappa+3)\bigl(\normalorder{\beta(z)\partial_z\gamma(z)}
                     +\normalorder{b(z)\partial_z c(z)}\bigr).
\end{equation}
For $\kappa\ne-3/2$, this follows from~\cite[Proposition~16]{Wood2020} by multiplying the Virasoro field by $2\kappa+3$ and using $a_m=\xi\alpha_m$. As in Section~\ref{subsec:wakimoto}, both sides act polynomially in $\kappa$, so \eqref{eq:wakimoto-sugawara-image} holds also at the critical level.

\begin{proposition}\label{prop:critical-wakimoto-miura}
Suppose $\kappa=-3/2$ and $\varphi(h(N))\ne0$. As algebras of operators on $\mathcal W_{N,\varepsilon}(\varphi)$, we have
\begin{equation}\label{eq:wakimoto-central-polynomials}
 \C[T(N-i)\mid i>0]=\C[a_{-i}\mid i>0].
\end{equation}
For each $\btheta=(\theta_i)_{i>0}\in\C^{\Z_{>0}}$ there is a unique Laurent series
\[
 \chi(z)=\sum_{j\le N}\chi_j z^{-j-1},\qquad
 \chi_j=\varphi(h(j))-\varepsilon\delta_{j,0}\quad(0\le j\le N),
\]
such that
\[
 [z^{-N+i-2}]\,\tfrac12\bigl(\chi(z)^2-\partial_z\chi(z)\bigr)=\theta_i\qquad(i>0).
\]
Then $M(\varphi;\btheta)\cong\mathcal F_\varepsilon$ as $\ghat$-modules, where the action on $\mathcal F_\varepsilon$ is given by \eqref{eq:wakimoto-currents} with $a(z)$ replaced by $\chi(z)$.
\end{proposition}
\begin{proof}
At the critical level the $a_j$ commute, and $a_j$ acts as $\varphi(h(j))-\varepsilon\delta_{j,0}$ for $j\ge0$. In particular, $a_N=\varphi(h(N))$ and $a_j=0$ for $j>N$. For $i>0$, comparing coefficients of $z^{-N+i-2}$ in \eqref{eq:wakimoto-sugawara-image} gives
\begin{equation}\label{eq:critical-miura-triangular}
 T(N-i)=\varphi(h(N))a_{-i}
   +\frac12\sum_{j=1-i}^{N-1}a_j a_{N-i-j}
   +\frac{N-i+1}{2}a_{N-i}.
\end{equation}
Both indices in the sum and the index $N-i$ are greater than $-i$. Thus \eqref{eq:critical-miura-triangular} expresses $T(N-i)$ as $\varphi(h(N))a_{-i}$ plus a polynomial in the $a_{-j}$ with $1\le j<i$. Since $\varphi(h(N))\ne0$, we obtain $a_{-1},a_{-2},\ldots$ successively, proving \eqref{eq:wakimoto-central-polynomials}. The same recursion with $T(N-i)=\theta_i$ determines $\chi_{-i}$ uniquely for each $i>0$.

As in~\cite[Theorem~6.2]{APT2026}, we now pass to a one-dimensional quotient of the Heisenberg module. On this quotient $a_j$ acts as $\chi_j$ for $j\le N$ and as zero for $j>N$. Tensoring the quotient map with the identity on $\mathcal F_\varepsilon$ gives the $\ghat$-module epimorphism
\[
 \mathcal W_{N,\varepsilon}(\varphi)\twoheadrightarrow\mathcal F_\varepsilon,\qquad
 w\otimes P(a_{-1},a_{-2},\ldots)v_\varphi\longmapsto P(\chi_{-1},\chi_{-2},\ldots)w.
\]
By \eqref{eq:critical-miura-triangular}, $T(N-i)$ acts on the image as $\theta_i$ for all $i>0$. Hence Theorem~\ref{thm:wakimoto-realization} gives an epimorphism
\[
 M(\varphi;\btheta)\twoheadrightarrow\mathcal F_\varepsilon,\qquad
 \bar u\longmapsto\omega_\varepsilon.
\]
Since $M(\varphi;\btheta)$ is irreducible by Theorem~\ref{thm:critical-scalar-simplicity}, this is an isomorphism.
\end{proof}

\section*{Acknowledgments}
Part of this work was carried out during the first author's visit to Wilfrid Laurier University,
and the authors gratefully acknowledge the hospitality of Professor Kaiming Zhao and Wilfrid Laurier University.
L.D. is partially supported by NSF of China (Grant 12501033) and the Guangdong Basic and Applied Basic Research Foundation (Grant 2024A1515110043). X.G. is partially supported by NSF of China (Grant 12471024).

\end{document}